\documentclass[12pt,reqno]{amsart}
\usepackage[a4paper,margin=1in]{geometry}
\usepackage{amsmath,amssymb,amsthm,mathtools}
\usepackage{ifxetex}
\ifxetex
\else
  \usepackage{microtype}
\fi
\usepackage{xcolor}
\usepackage{graphicx}
\usepackage[labelsep=period]{caption}
\usepackage{placeins}
\usepackage{etoolbox}
\usepackage{hyperref}
\hypersetup{colorlinks=true,linkcolor=blue,citecolor=red,urlcolor=blue}

\numberwithin{equation}{section}
\theoremstyle{plain}
\newtheorem{theorem}{Theorem}[section]
\newtheorem{lemma}[theorem]{Lemma}
\newtheorem{corollary}[theorem]{Corollary}
\newtheorem{proposition}[theorem]{Proposition}

\theoremstyle{definition}
\newtheorem{definition}[theorem]{Definition}

\theoremstyle{remark}
\newtheorem{remark}[theorem]{Remark}
\newtheorem*{remark*}{Remark}

\newcommand{\supp}{\operatorname{supp}}
\makeatletter
\@ifundefined{subjclassname@2020}{%
  \@namedef{subjclassname@2020}{\textup{2020} Mathematics Subject Classification}%
}{}
\patchcmd{\@setaddresses}{\/:\space}{\/.\space}{}{}
\patchcmd{\@setaddresses}{\/:\space}{\/.\space}{}{}
\patchcmd{\@setaddresses}{\/:\space}{\/.\space}{}{}
\makeatother
\title[Weak tiling and spectrality]{Weak Tiling and Spectrality of Self-Similar Measures}
\author{Ming-liang Chen}
\address{School of Mathematics and Computer Science, Gannan Normal University, Ganzhou 341000, People's Republic of China}
\email{mathcml@163.com}
\author{Jing-cheng Liu}
\address{Key Laboratory of Computing and Stochastic Mathematics (Ministry of Education), School of Mathematics and Statistics, Hunan Normal University, Changsha, Hunan 410081, P.R. China}
\email{jcliu@hunnu.edu.cn}
\author{Jia Zheng}
\address{School of Mathematical Science, Jiangxi Science and Technology Normal University, Nanchang, Jiangxi 330038, P.R. China}
\email{zhengjiamath@163.com}
\date{}
\begin{document}
\flushbottom
\allowdisplaybreaks[2]
\clubpenalty=600
\widowpenalty=700
\displaywidowpenalty=500
\brokenpenalty=300
\setlength{\parskip}{0pt plus 1pt}
\setlength{\medskipamount}{5pt plus 2pt minus 1.4pt}
\setlength{\abovedisplayskip}{5pt plus 2pt minus 1.5pt}
\setlength{\belowdisplayskip}{5pt plus 2pt minus 1.5pt}
\setlength{\abovedisplayshortskip}{0pt plus 2pt}
\setlength{\belowdisplayshortskip}{3pt plus 2pt minus 1pt}
\setlength{\intextsep}{9pt plus 3pt minus 2pt}

\begin{abstract}
Let $D$ be a finite set of nonnegative integers containing $0$ and let $q=\#D\geq2$.
Suppose that the self-similar measure associated with the maps $S_d(x)=(x+d)/b$, $d\in D$, is spectral for some $b>1$.
From a spectrum, we construct a nonnegative sequence $(a_n)$ with $a_0=q$ and $\sum_{d\in D}a_{n+d}=q$ for every $n\in\mathbb Z$.
We use the sequence to prove that the polynomial $P_D(z)=\sum_{d\in D}z^d$ has at least $q-1$ distinct roots on the unit circle.
Equality forces $D$ to be a complete residue system modulo $q$.
The same sequence also shows that $D$ weakly tiles its complement in $\mathbb Z$.
If all the roots on the unit circle satisfy $z^{p^A}=1$ for a common prime power $p^A$, then $D$ tiles $\mathbb Z$.
Finally, using a construction of Fan and Kiss (arXiv:2612.15147v1), we exhibit a set of $10\,800$ integers
that does not tile $\mathbb Z$ but admits a normalized weak tiling weight $w$ of period $N=324\,000$ with $w(0)=1$ and $\widehat w\geq0$ on $\mathbb Z_N$.
\end{abstract}
\maketitle

\section{Introduction}
\subsection{\texorpdfstring{Spectral measures and digit sets}{Spectral measures and digit sets}}
A compactly supported Borel probability measure $\mu$ on $\mathbb{R}^n$ is spectral if there is a countable set $\Lambda\subset\mathbb{R}^n$ such that $E(\Lambda)=\{e_\lambda:\lambda\in\Lambda\}$, where $e_\lambda(x)=e^{2\pi i\ <\lambda, x>}$,  forms an orthonormal basis for $L^2(\mu)$. We call $\Lambda$ a spectrum of $\mu$.  If a spectral measure $\mu$ is the normalized Lebesgue measure restricted to a Lebesgue measurable set $\Omega\subseteq\mathbb{R}^n$ of positive and finite measure, then we say $\Omega$ is a \emph{spectral set}.

\medskip
Fuglede \cite{Fuglede1974} conjectured that a bounded measurable set
$\Omega\subset\mathbb{R}^n$ of positive Lebesgue measure is spectral if and
only if it tiles $\mathbb{R}^n$ by translations.
The conjecture holds for a union of two intervals~\cite{Laba2001} and for convex bodies in every dimension~\cite{LevMatolcsi2022}.
For general sets in higher dimensions both implications fail~\cite{Tao2004,KolountzakisMatolcsi2006}.
Analogues of the conjecture hold in $\mathbb Q_p$~\cite{FanFanLiaoShi2019} and in certain finite groups~\cite{IosevichMayeliPakianathan2017,Shi2019}  and the references therein.
Although spectral sets have been well studied, admitting a complete classification of spectral measures remains challenging. By~\cite{HeLaiLau2013}, every spectral measure $\mu$ is of pure type. Thus $\mu$ is either discrete, singularly continuous or absolutely continuous with respect to Lebesgue measure.

\medskip
In the absolutely continuous case, $\mu$ coincides with normalized Lebesgue measure on a measurable set~\cite{DutkayLai2014}.
By~\cite{JorgensenPedersen1998}, the Cantor measure with contraction ratio $\rho=1/4$ and digit set $\{0,2\}$ is a singular continuous spectral measure. This discovery  motivates a separate, dedicated investigation into singular spectral measures.  Following the work of Jorgensen and Pedersen \cite{JorgensenPedersen1998}, Hu and Lau \cite{Lau2008} studied infinite orthogonal sets of exponential functions for the Bernoulli convolution measures $\mu_{\rho,\{0,1\}}$ with $0<\rho<1$.
 Dai \cite{Dai2012} gave a complete description of the spectrality of $\mu_{\rho,\{0,1\}}$. Later, Dai, He and Lau extended $\mu_{\rho,\{0,1\}}$ to the $N$-Bernoulli convolution measures $\mu_{\rho,D}$, where $D=\{0, 1, \cdots, N-1\}$ is a consecutive digit set for any positive integer $N\geq 2$. By~\cite{DaiHeLau2014}, $\mu_{\rho,D}$ is a spectral measure if and only if $\rho^{-1}=p$ is an integer and $N$ divides $p$.

\medskip
We now allow gaps between the digits and write $b=\rho^{-1}>1$.
Let $D$ be a finite set of nonnegative integers with $0\in D$ and $q=\#D\geq2$.
The maps $\{S_d(x)=(x+d)/b\}_{d\in D}$ define an iterated function system (IFS).
By~\cite{Hutchinson_1981}, there is a unique Borel probability measure $\mu_{b,D}$ satisfying
\begin{equation}\label{eq:ifs-intro}
 \mu_{b,D}=\frac1q\sum_{d\in D}\mu_{b,D}\circ S_d^{-1}.
\end{equation}
The support $K$ of $\mu_{b,D}$ is the unique nonempty compact set satisfying $K=\bigcup_{d\in D}S_d(K)$.

\medskip
In this work,  we are interested in what conditions must $D$ satisfy for $\mu_{b,D}$ to be spectral for {\it some} $b>1$? To do so,
we need to introduce the digit polynomial $P_D$, the mask $m_D$ and the set $U_D$ of distinct roots of $P_D$ on the unit circle.
\begin{equation}\label{eq:mask-intro}
 P_D(z)=\sum_{d\in D}z^d,\quad m_D(t)=q^{-1}P_D(e^{2\pi it}),\quad
 U_D=\{z\in\mathbb C:|z|=1,\ P_D(z)=0\}.
\end{equation}
Write $\mathcal Z(f)$ for the zero set of a function $f$ on its real domain.
It is known that
for $q$ consecutive digits, the roots of $P_D$ are the $q-1$ nontrivial $q$th roots of unity.
Our first result shows that $q-1$ is a lower bound for $\#U_D$ whenever $\mu_{b,D}$ is spectral.
\begin{theorem}\label{thm:main1}
Suppose that $\mu_{b,D}$ is spectral.
Then $\#U_D\geq q-1$.
If equality holds, then
$U_D=\{e^{2\pi i j/q}:1\leq j\leq q-1\}$ and $D$ is a complete residue system modulo $q$.
\end{theorem}

\medskip
In the following, we use a spectrum $\Lambda$ of $\mu=\mu_{b,D}$ to construct a sequence satisfying
\begin{equation}\label{eq:recurrence-intro}
 0\leq a_n\leq q,\qquad a_0=q,\qquad \sum_{d\in D}a_{n+d}=q\quad(n\in\mathbb Z).
\end{equation}
\begin{enumerate}
\setlength{\itemsep}{\medskipamount}
\item[(i)] For $\lambda\in\Lambda$, we have $e_\lambda(x+n/b)=e^{2\pi i n\lambda/b}e_\lambda(x)$.
By orthogonality, translation by $n/b$ preserves the norm of every finite linear combination of the $e_\lambda$.
By completeness, the translation extends to a unitary operator $U^{-n}$ on $L^2(\mu)$ (see Lemma~\ref{lem:recurrence}).

\item[(ii)] Write $\nu_d=\mu\circ S_d^{-1}$ and take $a_n=\int |U^{-n}f|^2\,d\nu_0$ for a unit vector $f$.
Since $S_d(x)+n/b=S_0(x)+(n+d)/b$, we have $a_{n+d}=\int |U^{-n}f|^2\,d\nu_d$.
The identity extends from finite exponential sums to $f$ by density since $\nu_d\leq q\mu$.
Summing over $d$ gives $q\|U^{-n}f\|_2^2=q$ by~\eqref{eq:ifs-intro}.
To obtain $a_0=q$, we choose $f$ supported on $K\cap[0,1/b)$.
For $d\ne0$ the set $S_d(K)$ lies in $[1/b,\infty)$, so $a_d=0$ (see~\eqref{eq:bounds} and~\eqref{eq:recurrence}).

\item[(iii)] The constant sequence $a_n=1$ satisfies the sum condition in~\eqref{eq:recurrence-intro}.
For $z\ne0$, adding $z^n$ changes the sum by $z^nP_D(z)$.
By Lemma~\ref{lem:bounded-recurrence}, $a_n=1+\sum_{z\in U_D}c_z z^n$.
The means of $a_n$ and $a_nz^{-n}$ are $1$ and $c_z$, respectively (see~\eqref{eq:coefficient-averages}).
Since $a_n\geq0$ and $|z|=1$, we have $|c_z|\leq1$.
At $n=0$ we obtain $q-1=\bigl|\sum_{z\in U_D}c_z\bigr|\leq\#U_D$.
\end{enumerate}

\subsection{\texorpdfstring{Weak tiling}{Weak tiling}}
By~\cite{LevMatolcsi2022}, every bounded spectral set of positive Lebesgue measure in $\mathbb R^n$ weakly tiles its complement.
For a spectral measure $\mu_{b,D}$ we obtain an analogous result for the digit set $D$ in $\mathbb Z$.
\begin{definition}\label{def:weak-tiling-integers}
Let $E\subseteq\mathbb Z$ and let $\chi_E$ denote its indicator.
The set $D$ {\it weakly tiles} $E$ if some nonnegative function $v$ on $\mathbb Z$ satisfies
\[
 (\chi_D*v)(n)=\sum_{d\in D}v(n-d)=\chi_E(n)\qquad(n\in\mathbb Z).
\]
We call $v$ a {\it weak tiling weight}. The translate $D+t$ has weight $v(t)$.
If $D$ weakly tiles $\mathbb Z\setminus D$, we call $D$ a {\it weak tile}.

\medskip
A nonnegative function $w$ on $\mathbb Z$ is a {\it normalized weak tiling weight} for $D$ if $\chi_D*w=\chi_{\mathbb Z}$ and $w(0)=1$.
If $\chi_D*\chi_T=\chi_{\mathbb Z}$ for some $T\subseteq\mathbb Z$, we call $D$ an {\it integer tile} and write $D\oplus T=\mathbb Z$.
Each integer then has a unique representation $d+t$ with $d\in D$ and $t\in T$.
\end{definition}

\medskip
The constant weight $1/q$ yields a weak tiling of $\mathbb Z$ for every $D$.
A normalized weak tiling weight exists if and only if $D$ is a weak tile.
Indeed, if $v\geq0$ and $\chi_D*v=\chi_{\mathbb Z\setminus D}$, then $0\leq v(0)\leq(\chi_D*v)(d)=0$ for any $d\in D$.
Since $\chi_D*\chi_{\{0\}}=\chi_D$, the function $w=v+\chi_{\{0\}}$ satisfies $w(0)=1$ and $\chi_D*w=\chi_{\mathbb Z}$.
Conversely, if $w$ is a normalized weak tiling weight for $D$, then $v=w-\chi_{\{0\}}$ is nonnegative and $\chi_D*v=\chi_{\mathbb Z\setminus D}$.

\medskip
By~\eqref{eq:recurrence-intro}, $w(t)=a_{-t}/q$ is a normalized weak tiling weight for $D$.

\begin{theorem}\label{thm:tiling-intro}
Suppose that $\mu_{b,D}$ is spectral. Then
\begin{enumerate}
\item[(i)] There exists a function $w$ on $\mathbb Z$ such that $0\leq w\leq1$, $w(0)=1$ and $\chi_D*w=\chi_{\mathbb Z}$. Thus $D$ is a weak tile.
\item[(ii)] If there is a prime power $p^A$ with $A\geq1$ such that $z^{p^A}=1$ for all $z\in U_D$, then $D$ tiles $\mathbb Z$.
\end{enumerate}
\end{theorem}

\medskip
Since $D$ itself has weight one, every other translate meeting $D$ has weight zero.
Thus $w$ vanishes on $(D-D)\setminus\{0\}$ by Lemma~\ref{lem:weak-tiling}.
To cover $h\notin D$, we need $h-d\notin D-D$ for some $d\in D$.
\begin{corollary}\label{cor:difference-obstruction}
Suppose that $h-D\subseteq D-D$ for some $h\in\mathbb Z\setminus D$.
Then $D$ is not a weak tile and $\mu_{b,D}$ is not spectral for any $b>1$.
\end{corollary}

\medskip
By~\cite{LiShi2026}, every weak tile admits a periodic normalized weak tiling weight.
Our proofs of Theorems~\ref{thm:main1} and~\ref{thm:tiling-intro} do not use the periodicity theorem.
In Corollary~\ref{cor:cyclotomic-weak-tiling} we use periodicity to sharpen the root bound.
If $D$ is a weak tile, at least $q-1$ elements of $U_D$ are roots of unity.
Under the root condition in Theorem~\ref{thm:tiling-intro}(ii), the expansion of $a_n$ shows that $p^A$ is a period of $w$.
Lemma~\ref{lem:prime-power-tiling} then provides a tiling complement.
Periodicity alone does not suffice.
In Proposition~\ref{prop:weak-not-tile} we use a construction of Fan and Kiss~\cite{FanKiss2026} to exhibit a weak tile $D$ that is not an integer tile.
For $D$ we construct a normalized weak tiling weight of period $N=324\,000$ that is positive definite on $\mathbb Z_N$.
The example leaves open whether spectrality forces $D$ to tile $\mathbb Z$.

\medskip
We now fix $D$ and study how spectrality depends on $b$.
By~\cite{AnWang2021}, spectrality of $\mu_{b,D}$ forces $b$ to be an integer whenever $\mathcal Z(m_D)$ lies in a lattice $\alpha\mathbb Z$.
If all the roots of $P_D$ lie on the unit circle, then all are roots of unity and the lattice condition holds.
When $\#D$ is prime, we can say more about the possible values of $b$.
\begin{theorem}\label{cyclotomic-prime-bases}
Let $p=\#D$ be prime and suppose that every root of $P_D$ lies on the unit circle.
\begin{enumerate}
\item[(i)] If $\mu_{b,D}$ is spectral, then $b$ is an integer. If $b\in p\mathbb N_+$, then $\mu_{b,D}$ is spectral.
\item[(ii)] If $b=\ell^s$ with $\ell$ prime and $s\in\mathbb N_+$, then $\mu_{b,D}$ is spectral if and only if $\ell=p$.
\item[(iii)] If every root of $P_D$ has order divisible by $p$, then $\mu_{b,D}$ is spectral if and only if $b\in p\mathbb N_+$.
\end{enumerate}
\end{theorem}

\medskip
The difference condition can also be useful when the lattice hypothesis fails.
In their work on spectral self-similar measures with four digits, An, He and Lai~\cite{AnHeLai2023} also considered $D=\{0,1,3,5,6\}$.
The question was whether $\mu_{b,D}$ could be spectral for some $b>1$.
No lattice $\alpha\mathbb Z$ contains all the zeros of $m_D$ (see Lemma~\ref{lem:roots}).
Corollary~\ref{cor:difference-obstruction} answers the question in the negative since $2\notin D$ and $2-D\subseteq D-D$.
\begin{corollary}\label{cor:five-digit-example}
For $D=\{0,1,3,5,6\}$, the measure $\mu_{b,D}$ is not spectral for any $b>1$.
\end{corollary}

\medskip
This paper is organized as follows.
In Section~\ref{sec:preliminaries} we collect the facts about Fourier transforms and tilings needed in the proofs.
In Section~\ref{sec:recurrence} we construct the sequence in~\eqref{eq:recurrence-intro} and prove Theorems~\ref{thm:main1} and~\ref{thm:tiling-intro} together with Corollary~\ref{cor:difference-obstruction}.
Section~\ref{sec:prime-cardinality} contains the proof of Theorem~\ref{cyclotomic-prime-bases}.
In Section~\ref{sec:even-deletions} we deduce Corollary~\ref{cor:five-digit-example} from a result for a larger family of digit sets.

\section{Preliminaries}\label{sec:preliminaries}
\subsection{\texorpdfstring{Fourier transforms and orthogonality}{Fourier transforms and orthogonality}}\label{subsec:fourier-orthogonality}
For a Borel probability measure $\mu$ on $\mathbb R^n$ we use the convention
\[
 \widehat\mu(\xi)=\int_{\mathbb R^n}e^{2\pi i\langle\xi,x\rangle}\,d\mu(x)
 \qquad(\xi\in\mathbb R^n).
\]
Given a countable set $\Lambda\subset\mathbb R^n$, let $\mathcal E_\Lambda=\{e_\lambda\mid\lambda\in\Lambda\}$.
We call $\Lambda$ an {\it orthogonal set} for $\mu$ if the exponentials in $\mathcal E_\Lambda$ are pairwise orthogonal in $L^2(\mu)$.
Each exponential has norm one and $\langle e_\lambda,e_{\lambda'}\rangle_\mu=\widehat\mu(\lambda-\lambda')$.
Thus $\Lambda$ is an orthogonal set for $\mu$ if and only if
\begin{equation}\label{eq:prelim-orthogonality}
 (\Lambda-\Lambda)\setminus\{0\}\subset\mathcal Z(\widehat\mu).
\end{equation}

\medskip
For $\mu=\mu_{b,D}$ we can describe the zero set explicitly.
Taking Fourier transforms in~\eqref{eq:ifs-intro}, one has $\widehat\mu(t)=m_D(t/b)\widehat\mu(t/b)$.
Iterating the identity $N$ times, we have
\[
 \widehat\mu(t)=\left(\prod_{j=1}^{N}m_D(t/b^j)\right)\widehat\mu(t/b^N)
 \qquad(t\in\mathbb R,\ N\geq1).
\]
For each fixed $t$, continuity at the origin implies that $\widehat\mu(t/b^N)\to1$ as $N\to\infty$.
It follows that $\widehat\mu(t)=\prod_{j\geq1}m_D(t/b^j)$.
For each fixed $t$, we have $\widehat\mu(t/b^N)\ne0$ for all sufficiently large $N$.
The finite product formula therefore implies that $\widehat\mu(t)=0$ if and only if $m_D(t/b^j)=0$ for some $j\geq1$.
Hence
\begin{equation}\label{eq:cyclotomic-fourier-zeros}
 \mathcal Z(\widehat\mu)=\bigcup_{j\geq1}b^j\mathcal Z(m_D).
\end{equation}

\medskip
The zeros of $m_D$ lie in a lattice $\alpha\mathbb Z$ for some $\alpha>0$ if and only if every $z\in U_D$ is a root of unity.
Recall from~\eqref{eq:mask-intro} that $m_D(t)=0$ precisely when $e^{2\pi it}\in U_D$.
If every $z\in U_D$ is a root of unity, take a positive common multiple $M$ of the orders, with $M=1$ if $U_D$ is empty.
Then $e^{2\pi iMt}=1$ at every zero $t$ of $m_D$, so $\mathcal Z(m_D)\subseteq M^{-1}\mathbb Z$.
Conversely, suppose that $\mathcal Z(m_D)\subseteq\alpha\mathbb Z$.
For $z\in U_D$, write $z=e^{2\pi it}$.
Both $t$ and $t+1$ are zeros of $m_D$, so $1\in\alpha\mathbb Z$.
Hence $\alpha=1/M$ for some positive integer $M$ and $z^M=1$.
\subsection{\texorpdfstring{Some facts about spectral measures}{Some facts about spectral measures}}
For $K=\supp\mu_{b,D}$ the sets $S_d(K)$ cover $K$.
We say that the IFS has {\it no overlap in measure} if $\mu_{b,D}(S_d(K)\cap S_e(K))=0$ whenever $d,e\in D$ and $d\ne e$.
In the proof of Proposition~\ref{prop:commuting-tiling}, we use the following result to identify the restriction of $\mu_{b,D}$ to $S_0(K)$.
\begin{theorem}[{\cite{DutkayHanJorgensen2009}}]\label{thm:prelim-no-overlap}
If $\mu_{b,D}$ is a spectral measure, then the IFS has no overlap in measure.
\end{theorem}

\begin{theorem}[{\cite{AnWang2021}}]\label{thm:prelim-an-wang}
Assume that $\mathcal Z(m_D)\subset\alpha\mathbb Z$ for some $\alpha>0$.
Then $\mu_{b,D}$ can be spectral only if $b$ is an integer.
\end{theorem}

\medskip
In the next lemma, $\mu_{R,B}$ denotes the self-affine measure associated with the maps $S_d(x)=R^{-1}(x+d)$, $d\in B$.
\begin{lemma}[{\cite{DutkayHaussermannLai2019}}]\label{lem:linear-change}
Let $R$ be an $n\times n$ integer matrix with all eigenvalues of modulus greater than one and let $B\subset\mathbb Z^n$ be finite and nonempty.
Suppose that $M$ is a nonsingular $n\times n$ integer matrix such that $R'=MRM^{-1}$ has integer entries.
Let $B'=MB$ and $M^{-T}=(M^T)^{-1}$.
Then $\Lambda$ is a spectrum of $\mu_{R,B}$ if and only if $M^{-T}\Lambda$ is a spectrum of $\mu_{R',B'}$.
\end{lemma}

\medskip
For the proof of sufficiency, we shall need a way to infer spectrality from the orthogonality of finitely many vectors.
\begin{definition}
Let $b>1$ be an integer and let $D,L\subset\mathbb Z$ be finite sets of the same positive cardinality.
We say that $(b,D,L)$ is a {\it Hadamard triple} if the matrix
\[
 H=\frac{1}{\sqrt{\#D}}\left(e^{2\pi i\frac{d\ell}{b}}\right)_{d\in D,\ \ell\in L}
\]
is unitary.
\end{definition}
\begin{theorem}[{\cite{LabaWang2002,DutkayHaussermannLai2019}}]\label{thm:prelim-hadamard}
If $(b,D,L)$ is a Hadamard triple, then $\mu_{b,D}$ is a spectral measure.
\end{theorem}

\subsection{\texorpdfstring{Weak tiling in Euclidean space}{Weak tiling in Euclidean space}}
It is useful to compare Definition~\ref{def:weak-tiling-integers} with the corresponding notion in $\mathbb R^n$.
In place of the weights assigned to individual translates one now allows a measure on the set of translation vectors.
\begin{definition}
Let $\Omega\subset\mathbb R^n$ be a bounded measurable set of positive measure and let $E\subset\mathbb R^n$ be measurable.
The set $\Omega$ {\it weakly tiles} $E$ by translations if some locally finite nonnegative Borel measure $\nu$ on $\mathbb R^n$ satisfies
\[
 (\chi_\Omega*\nu)(x)=\int_{\mathbb R^n}\chi_\Omega(x-y)\,d\nu(y)=\chi_E(x)
\]
for Lebesgue almost every $x\in\mathbb R^n$.
\end{definition}
For $\nu=\sum_{t\in T}\delta_t$ with $T$ locally finite, the integral counts the translates $\Omega+t$ containing $x$.
In that case the translates tile $E$ up to a null set.
By~\cite{LevMatolcsi2022}, if $\Omega$ is spectral, we can choose a measure $\nu$ for $E=\mathbb R^n\setminus\Omega$.

\medskip
For a bounded measurable set $A\subset\mathbb R^n$, let
$\Delta(A)=\{t\in\mathbb R^n\mid |A\cap(A+t)|>0\}$.
If $\chi_A*\nu=\chi_{\mathbb R^n\setminus A}$ almost everywhere, integration over $A$ gives $\int |A\cap(A+t)|\,d\nu(t)=0$.
Hence $\nu(\Delta(A))=0$.
A bounded measurable set $B$ is a {\it packing region} for $A$ if $\Delta(B)\subseteq\Delta(A)$.
Suppose that $A$ has a packing region $B$ containing $A$ with $|B|>|A|>0$.
By~\cite{KolountzakisLevMatolcsi2023}, $A$ cannot weakly tile $\mathbb R^n\setminus A$.
For a finite set $D\subset\mathbb Z$ the analogue of $\Delta(A)$ is just $D-D$.
Indeed, $D\cap(D+t)$ is nonempty precisely when $t\in D-D$.
We shall return to the comparison after the proof of Corollary~\ref{cor:difference-obstruction}.

\subsection{\texorpdfstring{Periodic weights}{Periodic weights}}\label{subsec:periodic-weights}
A weight of period $M\in\mathbb N_+$ may be viewed as a function on the cyclic group $\mathbb Z_M=\mathbb Z/M\mathbb Z$.
For $G=\mathbb Z$ or $\mathbb Z_M$ we write $(f*g)(n)=\sum_{r\in G}f(r)g(n-r)$ whenever the sum converges absolutely.
On $\mathbb Z_M$ we use the Fourier transform $\widehat f(k)=\sum_{n=0}^{M-1}f(n)e^{-2\pi i nk/M}$.
The convolution and inversion formulas then take the form
\begin{equation}\label{eq:prelim-finite-fourier}
 \widehat{f*g}(k)=\widehat f(k)\widehat g(k),\qquad
 f(n)=\frac{1}{M}\sum_{k=0}^{M-1}\widehat f(k)e^{2\pi i nk/M}.
\end{equation}
Assume that the digits in $D$ are distinct modulo $M$ and denote the set of residues by $\overline D$.
Then $\widehat{\chi_{\overline D}}(k)=P_D(e^{-2\pi i k/M})$.
For a set $B\subset\{0,\ldots,M-1\}$ we use the same letter for its image in $\mathbb Z_M$.
The symbol $\oplus$ denotes a sum with unique representations.
For each $n\in\mathbb Z$, a pair $(d,\beta)\in D\times B$ with $d+\beta\equiv n\pmod M$ determines a unique integer $k=(n-d-\beta)/M$.
Conversely, every representation $n=d+\beta+kM$ determines such a pair.
Since the digits are distinct modulo $M$, we have
\[
 \overline D\oplus B=\mathbb Z_M
 \quad\Longleftrightarrow\quad
 D\oplus(B+M\mathbb Z)=\mathbb Z.
\]

\medskip
A function $f$ on $\mathbb Z_M$ is {\it positive definite} if $\sum_{j,k}c_j\overline{c_k}f(x_j-x_k)\geq0$ for every finite choice of $x_j\in\mathbb Z_M$ and $c_j\in\mathbb C$.
Equivalently, $\widehat f\geq0$.
Indeed, by~\eqref{eq:prelim-finite-fourier} the quadratic form equals
$M^{-1}\sum_{\ell=0}^{M-1}\widehat f(\ell)|\sum_j c_je^{2\pi i\ell x_j/M}|^2$,
which is nonnegative if $\widehat f\geq0$.
Conversely, for $x_j=j$ and $c_j=e^{-2\pi i rj/M}$, $0\leq j<M$, the quadratic form equals $M\widehat f(r)$.
In particular, a real positive definite function is even.
Following~\cite{KissLondnerMatolcsiSomlai2025}, we say that $A\subset\mathbb Z_M$ {\it pd-tiles} $\mathbb Z_M$ if some function $f$ on $\mathbb Z_M$ satisfies
\[
 \chi_A*f=\chi_{\mathbb Z_M},\qquad f(0)=1,\qquad f\geq0,\qquad\widehat f\geq0.
\]
The first three conditions define a normalized weak tiling weight on $\mathbb Z_M$ for $A$. The fourth requires positive definiteness.
Lemma~\ref{lem:prime-power-tiling} uses only the first three. The example in Subsection~\ref{subsec:weak-not-tile} satisfies all four.

\subsection{\texorpdfstring{Cyclotomic factors}{Cyclotomic factors}}
When the digits of $D$ are distinct modulo $M$, the substitution $z=e^{-2\pi i k/M}$ identifies the zeros of $\widehat{\chi_{\overline D}}$ on $\mathbb Z_M$ with the roots $z$ of $P_D$ satisfying $z^M=1$.
Recall that the order $\operatorname{ord}(z)$ of a root of unity $z$ is the least positive integer $N$ for which $z^N=1$.
The $N$th cyclotomic polynomial $\Phi_N$ is monic and irreducible over $\mathbb Q$.
Thus if a polynomial $P\in\mathbb Z[z]$ vanishes at a root of order $N$, then $\Phi_N$ divides $P$ in $\mathbb Z[z]$.
We shall use the following identities, where $p$ is prime and $a\geq1$.
\[
 z^N-1=\prod_{d\mid N}\Phi_d(z),\qquad
 \Phi_{p^a}(z)=\sum_{j=0}^{p-1}z^{jp^{a-1}}.
\]
The values of $\Phi_N$ at $1$ are useful because $P_D(1)$ counts the digits in $D$.
\begin{lemma}\label{lem:prelim-cyclotomic-values}
Let $N>1$. If $N=p^a$ for a prime $p$ and an integer $a\geq1$, then $\Phi_N(1)=p$.
For all other $N>1$ we have $\Phi_N(1)=1$.
\end{lemma}
\begin{proof}
The first assertion follows by setting $z=1$ in the formula for $\Phi_{p^a}$.
For the second, divide the factorization of $z^N-1$ by $z-1$ and set $z=1$.
We find that $N=\prod_{d\mid N,\ d>1}\Phi_d(1)$.

\medskip
Suppose that $N$ has at least two distinct prime divisors.
If $p^a$ is the largest power of $p$ dividing $N$, then $p,p^2,\ldots,p^a$ are all proper divisors of $N$.
The corresponding factors have product $\prod_{j=1}^a\Phi_{p^j}(1)=p^a$.
Multiplying over all primes $p$ dividing $N$, we recover $N$.
By induction on $N$ each remaining proper divisor $d>1$ contributes $1$.
Consequently $\Phi_N(1)=1$.
\end{proof}

\medskip
Let $\mathcal S_D$ be the set of prime powers $s>1$ for which $\Phi_s$ divides $P_D$.
By~\cite{CovenMeyerowitz1999}, if $D$ tiles $\mathbb Z$, then
\begin{equation}\label{eq:cm-necessary}
 \#D=\prod_{s\in\mathcal S_D}\Phi_s(1).
\end{equation}
By Lemma~\ref{lem:prelim-cyclotomic-values}, each $s=p^j$ in $\mathcal S_D$ contributes exactly one factor of $p$.
In Proposition~\ref{prop:weak-not-tile} we use~\eqref{eq:cm-necessary} to rule out an integer tiling without having to prescribe a period.

\medskip
We use the following theorem to choose a periodic normalized weak tiling weight in Corollary~\ref{cor:cyclotomic-weak-tiling}.
\begin{theorem}[{\cite{LiShi2026}}]\label{thm:prelim-periodic-weak-tiling}
Let $L$ be the least common multiple of the orders of the roots of unity in $U_D$, with $L=1$ if $U_D$ contains no root of unity.
If $D$ admits a normalized weak tiling weight, then there exists an $L$-periodic function $y\geq0$ on $\mathbb Z$ such that $y(0)=1$ and $\chi_D*y=\chi_{\mathbb Z}$.
\end{theorem}
By~\cite{LiShi2026}, a given normalized weak tiling weight need not be periodic.
Even a periodic weight may take values strictly between zero and one.

\section{From completeness to weak tiling}\label{sec:recurrence}

The proofs of Theorems~\ref{thm:main1} and~\ref{thm:tiling-intro}(i) have a common starting point.
From a spectrum of $\mu_{b,D}$ we shall construct a sequence satisfying \eqref{eq:recurrence-intro}.
The sum of the terms over each translate of $D$ is $q$.
Subtracting $1$ from each term leads to a homogeneous equation with characteristic polynomial $P_D$.
Taking $w(n)=a_{-n}/q$, we obtain a normalized weak tiling weight for $D$.

\subsection{The recurrence and the root bound}
Consider first the case $b=2$ and $D=\{0,1\}$, so that $\mu_{b,D}=\chi_{[0,1]}\,dx$.
The two maps send $[0,1)$ onto the left and right halves of the interval.
On $L^2([0,1))$ let $(M_0g)(x)=2\chi_{[0,1/2)}(x)g(x)$ and let $U$ be translation by $\frac12$ modulo $1$, namely $(Ug)(x)=g((x-\frac12)\bmod 1)$.
Since $U$ interchanges the two halves, $UM_0U^{-1}$ is multiplication by $2\chi_{[1/2,1)}$.
In particular, $M_0+UM_0U^{-1}=2I$.
To distinguish the two halves, take the unit vector $f=\sqrt{2}\,\chi_{[0,1/2)}$ supported on the left half.
Then
\[
 a_n=\langle U^nM_0U^{-n}f,f\rangle=1+(-1)^n
 \qquad(n\in\mathbb Z).
\]
In particular, the sum $a_n+a_{n+1}$ is always $2$ and $a_0=2$.

\medskip
In the interval example, translation by $\frac12$ modulo $1$ acts on each exponential by a scalar factor.
Indeed, $Ue_\lambda=e^{-2\pi i\lambda/2}e_\lambda$ for $\lambda\in\mathbb Z$.
For a spectrum $\Lambda$ of $\mu_{b,D}$ we define $U$ by $Ue_\lambda=e^{-2\pi i\lambda/b}e_\lambda$ for $\lambda\in\Lambda$.
To see why the factor $e^{-2\pi i\lambda/b}$ is useful, consider the measures $\nu_d=(S_d)_*\mu_{b,D}$.
For every Borel set $E$ we have $\nu_d(E)=\nu_0(E-d/b)$.
In Lemma~\ref{lem:recurrence} we use the action of $U$ on the exponential basis to express the translation of $\nu_0$ by $d/b$ as the operator identity $M_d=U^dM_0U^{-d}$.

\medskip
Recall that we seek a sequence satisfying \eqref{eq:recurrence-intro}, namely
\[
 0\leq a_n\leq q,\qquad a_0=q,\qquad \sum_{d\in D}a_{n+d}=q\quad(n\in\mathbb Z).
\]
The index $n$ counts powers of $U$. We use only the first level of the IFS.
\begin{lemma}\label{lem:recurrence}
Suppose that $\mu_{b,D}$ is spectral.
Then there exists a real sequence $(a_n)_{n\in\mathbb Z}$ satisfying \eqref{eq:recurrence-intro} with $a_d=0$ for $d\in D\setminus\{0\}$.
\end{lemma}
\begin{proof}
Take $\mu=\mu_{b,D}$ and $\nu_d=(S_d)_*\mu$ for $d\in D$.
The identity $\sum_{d\in D}\nu_d=q\mu$ in \eqref{eq:ifs-intro} implies that $\nu_d\leq q\mu$ for each $d$.
Hence the Radon--Nikodym derivatives $r_d=d\nu_d/d\mu$ exist and satisfy
\[
 0\leq r_d\leq q,\qquad \sum_{d\in D}r_d=q
 \quad\mu\text{-almost everywhere}.
\]
To each $d\in D$ we associate the multiplication operator $(M_dg)(x)=r_d(x)g(x)$ on $L^2(\mu)$.
Then $0\leq M_d\leq qI$ and $\sum_{d\in D}M_d=qI$.

\medskip
Fix a spectrum $\Lambda$ of $\mu$.
Since $\mathcal E_\Lambda$ is an orthonormal basis and each factor $e^{-2\pi i\lambda/b}$ has modulus one, the formula
\[
 Ue_\lambda=e^{-2\pi i\lambda/b}e_\lambda\qquad(\lambda\in\Lambda)
\]
defines a unitary operator $U$ on $L^2(\mu)$.
We claim that $M_d=U^dM_0U^{-d}$ for each $d\in D$.
To verify the claim, we compare the matrix entries of the two operators in the basis $\mathcal E_\Lambda$.
For $\kappa,\lambda\in\Lambda$, we compute from the definition of $\nu_d$
\begin{align*}
 \langle M_de_\kappa,e_\lambda\rangle
 &=\int e^{2\pi i(\kappa-\lambda)y}\,d\nu_d(y)\\
 &=\int e^{2\pi i(\kappa-\lambda)(x+d)/b}\,d\mu(x)\\
 &=e^{2\pi i d(\kappa-\lambda)/b}\langle M_0e_\kappa,e_\lambda\rangle.
\end{align*}
Conjugation by $U^d$ introduces precisely the factor $e^{2\pi i d(\kappa-\lambda)/b}$.
Indeed, since $U^{-d}e_\lambda=e^{2\pi i d\lambda/b}e_\lambda$, we have
\begin{align*}
 \langle U^dM_0U^{-d}e_\kappa,e_\lambda\rangle
 &=\langle M_0U^{-d}e_\kappa,U^{-d}e_\lambda\rangle\\
 &=e^{2\pi i d(\kappa-\lambda)/b}\langle M_0e_\kappa,e_\lambda\rangle.
\end{align*}
Fix $\kappa\in\Lambda$.
The vector $M_de_\kappa-U^dM_0U^{-d}e_\kappa$ is orthogonal to every $e_\lambda$ with $\lambda\in\Lambda$.
Completeness of $\mathcal E_\Lambda$ now implies $M_de_\kappa=U^dM_0U^{-d}e_\kappa$.
By linearity we have $M_dh=U^dM_0U^{-d}h$ whenever $h=\sum_{\kappa\in F}b_\kappa e_\kappa$ with $F\subseteq\Lambda$ finite.
Given $g\in L^2(\mu)$, choose a sequence $h_j$ of such sums converging to $g$ in $L^2(\mu)$.
The boundedness of $M_d$ and $U^dM_0U^{-d}$ allows us to pass to the limit in $M_dh_j=U^dM_0U^{-d}h_j$.
Recalling that $\sum_{d\in D}M_d=qI$, we conclude that
\begin{equation}\label{eq:conjugacy}
 M_d=U^dM_0U^{-d}\quad(d\in D),\qquad
 \sum_{d\in D}U^dM_0U^{-d}=qI.
\end{equation}

\medskip
For a unit vector $f\in L^2(\mu)$, define
\[
 a_n=\langle U^nM_0U^{-n}f,f\rangle\qquad(n\in\mathbb Z).
\]
We choose $f$ so that $a_0=q$.
Since $a_0=\int r_0|f|^2\,d\mu$ and $r_0\leq q$, we seek a set $B$ of positive $\mu$-measure on which $r_0=q$ almost everywhere.

\medskip
Since $\min D=0$, the identity $K=\bigcup_{d\in D}S_d(K)$ implies that $\min K=(\min K)/b$. As $b>1$, we have $\min K=0$.
Near the left endpoint of $K$ only the digit $0$ contributes to $\mu$.
To see why, let $B=K\cap[0,1/b)$.
Since $K\subseteq[0,\infty)$, we have $B=K\cap(-1/b,1/b)$.
The open interval $(-1/b,1/b)$ contains $0\in\supp\mu$, so $\mu(B)>0$.
For $d\ne0$ we have $d\geq1$ and hence $S_d(K)\subseteq[1/b,\infty)$.
The measure $\nu_d$ is supported on $S_d(K)$, so $\int_B r_d\,d\mu=\nu_d(B)=0$.
By nonnegativity, $r_d=0$ almost everywhere on $B$ for every $d\ne0$.
Consequently $\sum_{d\in D}r_d=q$ reduces to $r_0=q$ almost everywhere on $B$.

\medskip
Take $f=\chi_B/\sqrt{\mu(B)}$.
For $d\in D$ we have $a_d=\langle M_df,f\rangle=\mu(B)^{-1}\int_B r_d\,d\mu$ by \eqref{eq:conjugacy}.
For arbitrary $n\in\mathbb Z$ the vector $U^{-n}f$ has norm one since $U$ is unitary.
Since $0\leq r_0\leq q$, we conclude that
\begin{equation}\label{eq:bounds}
 0\leq a_n=\int r_0|U^{-n}f|^2\,d\mu\leq q,\qquad
 a_0=q,\qquad a_d=0\quad(d\in D\setminus\{0\}).
\end{equation}
To sum over $n+D$, we conjugate the sum in~\eqref{eq:conjugacy} by $U^n$.
Since $\|f\|=1$, we obtain
\begin{equation}\label{eq:recurrence}
 \sum_{d\in D}a_{n+d}
 =\left\langle U^n\left(\sum_{d\in D}U^dM_0U^{-d}\right)U^{-n}f,f\right\rangle
 =q\qquad(n\in\mathbb Z).
\end{equation}
\end{proof}

\medskip
For a union of two disjoint intervals $I_1$ and $I_2$, {\L}aba~\cite{Laba2001} used Parseval's identity with the test function $\chi_{I_1}e_\lambda$.
Since the function vanishes on $I_2$, only $I_1$ enters the computation of its Fourier coefficients.
In Lemma~\ref{lem:recurrence} we choose $f$ for a similar reason.
On $B$ only $\nu_0$ contributes to $q\mu$, so $a_0$ accounts for the entire sum $\sum_{d\in D}a_d=q$.

\medskip
The constant sequence $a_n=1$ satisfies~\eqref{eq:recurrence}.
For $z\ne0$, adding $z^n$ preserves the sum precisely when $P_D(z)=0$.
Indeed, $\sum_{d\in D}(1+z^{n+d})=q+z^nP_D(z)$.
If we also require boundedness as $n\to\pm\infty$, then $|z|=1$.
The next lemma shows that every bounded solution arises by adding a linear combination of such terms.
Even a multiple root contributes at most one term.
For the relation between bounded solutions of linear recurrences and roots on the unit circle, see also Akhmedov and Fulghesu~\cite{AkhmedovFulghesu2019}.

\begin{lemma}\label{lem:bounded-recurrence}
Let $z_1,\ldots,z_r$ be the distinct roots of $P_D(z)=\sum_{d\in D}z^d$ on the unit circle, so that $U_D=\{z_1,\ldots,z_r\}$.
If a bounded complex sequence $(a_n)_{n\in\mathbb Z}$ satisfies $\sum_{d\in D}a_{n+d}=q$ for all $n\in\mathbb Z$, then there exist constants $c_1,\ldots,c_r\in\mathbb C$ such that
\begin{equation}\label{eq:an}
 a_n=1+\sum_{j=1}^r c_jz_j^n\qquad(n\in\mathbb Z).
\end{equation}
In particular, $a_n=1$ for all $n$ if $U_D=\varnothing$.
If $z^M=1$ for all $z\in U_D$ and some positive integer $M$, then $a_{n+M}=a_n$ for all $n\in\mathbb Z$.
\end{lemma}
\begin{proof}
Subtracting $1$ from each term, we get a bounded sequence $h_n=a_n-1$ satisfying $\sum_{d\in D}h_{n+d}=0$ since $\#D=q$.
Let $T$ be the shift $(Tu)_n=u_{n+1}$.
The equation for $h$ takes the form $P_D(T)h=0$.
Note that $P(T)h$ is bounded for every polynomial $P(z)=\sum_{k=0}^m p_kz^k$.
Indeed, $(P(T)h)_n=\sum_{k=0}^m p_kh_{n+k}$ is a finite linear combination of translates of $h$.

\medskip
We first show that we may omit all factors of $P_D$ corresponding to roots off the unit circle.
Let $P$ be any divisor of $P_D$ for which $P(T)h=0$.
At the first step we take $P=P_D$.
Write $P(z)=(z-\zeta)Q(z)$ and set $u=Q(T)h$.
Then $(T-\zeta I)u=0$, or equivalently $u_{n+1}=\zeta u_n$.
Since $P_D(0)=1$, we have $\zeta\ne0$.
Solving in both directions, we find $u_n=c\zeta^n$ for all $n\in\mathbb Z$ with $c=u_0$.
If $|\zeta|>1$, boundedness of $u$ as $n\to+\infty$ forces $c=0$.
For $|\zeta|<1$ we reach the same conclusion by letting $n\to-\infty$.
In either case $Q(T)h=0$ as desired.

\medskip
Next, suppose that $|\zeta|=1$ and that $z-\zeta$ divides $Q$ as well.
Writing $Q(z)=(z-\zeta)S(z)$, we see that the bounded sequence $v=S(T)h$ satisfies $v_{n+1}-\zeta v_n=u_n=c\zeta^n$.
Divide by $\zeta^{n+1}$ and sum over $0\leq n<N$ to get
\[
 \frac{v_N}{\zeta^N}-v_0
 =\sum_{n=0}^{N-1}\left(\frac{v_{n+1}}{\zeta^{n+1}}-\frac{v_n}{\zeta^n}\right)
 =\frac{Nc}{\zeta}.
\]
Since $|\zeta|=1$ and $v$ is bounded, $v_N/\zeta^N-v_0$ stays bounded as $N\to\infty$.
Hence $c=0$ and again $Q(T)h=0$.
Repeating the argument leaves just one factor $z-\zeta$ for each root $\zeta$ on the unit circle.

\medskip
Since $P_D$ is monic, we are left with $R(T)h=0$ where $R(z)=\prod_{j=1}^r(z-z_j)$.
For $r=0$ we have $R=1$ and hence $h=0$, so $a_n=1$ for all $n$.
Let $r\geq1$.
To recover the term corresponding to $z_j$, take $R_j(z)=R(z)/(z-z_j)$.
Then $R_j(z_j)\ne0$ and $R_j(z_k)=0$ for $k\ne j$.
It follows that $\sum_{j=1}^rR_j(z)/R_j(z_j)=1$.
Indeed, the difference between the two sides is a polynomial of degree at most $r-1$ with $r$ distinct zeros $z_1,\ldots,z_r$.
Substituting $T$ for $z$ and applying the resulting identity to $h$, we get
\[
 h=\sum_{j=1}^r h^{(j)},\qquad
 h^{(j)}=\frac{R_j(T)h}{R_j(z_j)},\qquad
 (T-z_j I)h^{(j)}=\frac{R(T)h}{R_j(z_j)}=0.
\]
For each $j$ we now have $h_{n+1}^{(j)}=z_jh_n^{(j)}$, so $h_n^{(j)}=c_jz_j^n$ with $c_j=h_0^{(j)}$.
Summing over $j$, we arrive at \eqref{eq:an} since $a_n=1+h_n$.
If $z_j^M=1$ for all $j$, then each term in \eqref{eq:an} has period $M$ and so $a_{n+M}=a_n$.
\end{proof}

\begin{proof}[Proof of Theorem~\ref{thm:main1}]
Suppose that $\mu_{b,D}$ is spectral.
By Lemma~\ref{lem:recurrence}, there exists a sequence satisfying~\eqref{eq:recurrence-intro}.
For any such sequence we shall prove that at least $q-1$ of the coefficients in~\eqref{eq:an} are nonzero.
Write $J=\{j:c_j\ne0\}$ in the expansion of Lemma~\ref{lem:bounded-recurrence}.
At $n=0$ we have
\[
 \sum_{j=1}^r c_j=a_0-1=q-1>0.
\]
To prove that $\#J\geq q-1$, we estimate the coefficients using the nonnegativity of $a_n$.

\medskip
We first recover the coefficients by averaging.
Recall that for $|w|=1$ and $w\ne1$ we have
\[
 \left|\frac{1}{N}\sum_{n=0}^{N-1}w^n\right|
 =\frac{|1-w^N|}{N|1-w|}\leq\frac{2}{N|1-w|}\longrightarrow0
 \quad(N\to\infty).
\]
Now $P_D(1)=q$, so none of the $z_j$ equals $1$.
Averaging \eqref{eq:an} therefore leaves only the constant term $1$.
If we first multiply \eqref{eq:an} by $z_j^{-n}$, the constant term becomes $c_j$.
All the other terms have mean zero since $z_j^{-1}\ne1$ and $z_k/z_j\ne1$ for $k\ne j$.
Thus
\begin{equation}\label{eq:coefficient-averages}
 \lim_{N\to\infty}\frac{1}{N}\sum_{n=0}^{N-1}a_n=1,\qquad
 \lim_{N\to\infty}\frac{1}{N}\sum_{n=0}^{N-1}a_nz_j^{-n}=c_j.
\end{equation}
In particular, the sequence determines the coefficients in~\eqref{eq:an} uniquely.
Since $a_n\geq0$ by~\eqref{eq:recurrence-intro} and $|z_j|=1$, the triangle inequality gives
\[
 \left|\frac{1}{N}\sum_{n=0}^{N-1}a_nz_j^{-n}\right|
 \leq \frac{1}{N}\sum_{n=0}^{N-1}a_n.
\]
Letting $N\to\infty$ and using \eqref{eq:coefficient-averages}, we find that $|c_j|\leq1$.
Consequently
\[
 q-1=\sum_{j\in J}\operatorname{Re}c_j\leq\sum_{j\in J}|c_j|\leq\#J\leq\#U_D.
\]

\medskip
Suppose now that $\#U_D=q-1$.
Then $\#J=q-1$ and every coefficient $c_j$ is nonzero.
Each $\operatorname{Re}c_j$ is at most $1$ and the sum over $J$ equals $\#J$.
Hence $\operatorname{Re}c_j=1$ for every $j\in J$.
Since $|c_j|\leq1$, we conclude that $c_j=1$ for $j\in J$.
Thus $S=\{1\}\cup U_D$ has $q$ elements and~\eqref{eq:an} becomes
\begin{equation}\label{eq:power-sum}
 a_n=\sum_{z\in S}z^n\qquad(n\in\mathbb Z).
\end{equation}
To prove that $S$ is closed under division, we first record a fact that follows from~\eqref{eq:recurrence-intro} alone.
For $e\in D$, take $n=-e$ to get $\sum_{d\in D}a_{d-e}=q$.
Since $a_0=q$ and all terms are nonnegative, $a_{d-e}=0$ for distinct $d,e\in D$.

\medskip
To pass from differences of digits to quotients of elements of $S$, consider the $q\times q$ matrix $H=q^{-1/2}(z^d)_{d\in D,z\in S}$.
By \eqref{eq:power-sum},
\[
 (HH^*)_{d,e}=\frac{1}{q}\sum_{z\in S}z^{d-e}
 =\frac{a_{d-e}}{q}=\delta_{d,e}.
\]
Thus $HH^*=I$ and since $H$ is square we also have $H^*H=I$.
For any two distinct elements $w,z\in S$ we therefore have
\[
 0=(H^*H)_{w,z}=\frac{1}{q}\sum_{d\in D}\overline{w^d}z^d
 =\frac{1}{q}P_D(z/w).
\]
Hence $z/w\in U_D\subset S$ when $z\ne w$.
For $z=w$ we have $z/w=1\in S$.

\medskip
For fixed $w\in S$, division by $w$ maps $S$ into $S$.
The map is injective and $S$ is finite, so division by $w$ permutes $S$.
Comparing the products before and after division by $w$, we get
\[
 \prod_{z\in S}z=\prod_{z\in S}\frac{z}{w}
 =w^{-q}\prod_{z\in S}z.
\]
Cancelling the nonzero product, we find that $w^q=1$ for every $w\in S$.
There are exactly $q$ elements in $S$, so $S$ is the set of all $q$th roots of unity.
Removing $1$ leaves $U_D=\{e^{2\pi i j/q}\mid 1\leq j\leq q-1\}$.
Finally, if two distinct digits $d,e$ were congruent modulo $q$, then $z^d=z^e$ for every $z\in S$.
The corresponding rows of $H$ would coincide, contrary to $HH^*=I$.
Hence the $q$ digits form a complete residue system modulo $q$.
\end{proof}

\medskip
Theorem~\ref{thm:main1} rules out spectrality for all $b>1$ in either of the following two cases.
\begin{corollary}\label{cor:nonsp}
Assume that either $\#U_D<q-1$ or $\#U_D=q-1$ and $D$ fails to represent all residue classes modulo $q$.
Then $\mu_{b,D}$ has no spectrum for any $b>1$.
\end{corollary}
\begin{proof}
If $\mu_{b,D}$ were spectral for some $b>1$, Theorem~\ref{thm:main1} would imply $\#U_D\geq q-1$.
The inequality excludes the first case and leaves only $\#U_D=q-1$.
But the equality case of Theorem~\ref{thm:main1} requires $D$ to be a complete residue system modulo $q$, a contradiction.
\end{proof}

\subsection{Weak tiling and integer tiling}
We first establish a necessary condition on the support of a normalized weak tiling weight.

\begin{lemma}\label{lem:weak-tiling}
Let $w$ be a normalized weak tiling weight for $D$.
Then $0\leq w\leq1$ on $\mathbb Z$ and
\begin{equation}\label{eq:difference-vanishing}
 w(t)=0\qquad\bigl(t\in(D-D)\setminus\{0\}\bigr).
\end{equation}
\end{lemma}
\begin{proof}
Since $0\in D$ and $w\geq0$, we have
$0\leq w(n)\leq\sum_{d\in D}w(n-d)=1$ for every $n\in\mathbb Z$.
For $a_n=qw(-n)$ we have $a_0=q$ and $\sum_{d\in D}a_{n+d}=q(\chi_D*w)(-n)=q$.
Hence $(a_n)$ satisfies~\eqref{eq:recurrence-intro}.
The observation following~\eqref{eq:power-sum} implies $w(e-d)=a_{d-e}/q=0$ for distinct $d,e\in D$.
\end{proof}

\medskip
For a weight of period $M$, we can study the tiling equation on $\mathbb Z_M$.
By~\cite{KissLondnerMatolcsiSomlai2025}, every pd-tile of $\mathbb Z_M$ tiles the group when $M$ is a power of a prime $p$.
For such periods we can dispense with positive definiteness.
In fact, the cyclotomic factors of $P_D$ tell us which powers of $p$ to use in constructing a tiling complement.

\begin{lemma}\label{lem:prime-power-tiling}
Let $M=p^A$, where $p$ is prime and $A\in\mathbb N_+$.
Suppose that $D$ admits a normalized weak tiling weight $w$ of period $M$.
Take $J=\{j\in\{1,\ldots,A\}\mid\Phi_{p^j}\mid P_D\}$ and let
\begin{equation}\label{eq:prime-power-complement}
 B=\bigoplus_{\substack{1\leq j\leq A\\j\notin J}}
       p^{j-1}\{0,1,\ldots,p-1\},
\end{equation}
where the empty sum stands for $\{0\}$.
With $B$ so defined, $q=p^{\#J}$ and $D\oplus(B+M\mathbb Z)=\mathbb Z$.
\end{lemma}
\begin{proof}
We first determine which Fourier coefficients of $w$ can be nonzero.
If $d,e\in D$ are congruent modulo $M$, then $w(d-e)=w(0)=1$.
By \eqref{eq:difference-vanishing} we must have $d=e$, so $\#\overline D=q$.
On $\mathbb Z_M$ the tiling equation thus takes the form $\chi_{\overline D}*w=\chi_{\mathbb Z_M}$.
Writing $\zeta=e^{2\pi i/M}$ and taking Fourier transforms, we get
\begin{equation}\label{eq:cyclic-weak-fourier}
 P_D(\zeta^{-k})\widehat w(k)
 =\begin{cases}M,&k=0,\\0,&1\leq k<M.\end{cases}
\end{equation}
At $k=0$ we have $\widehat w(0)=M/q$.
Now let $1\leq k<M$ and suppose that $\widehat w(k)\ne0$.
Then $P_D(\zeta^{-k})=0$.
The order of $\zeta^{-k}$ is a power $p^j$ with $1\leq j\leq A$.
The minimal polynomial of $\zeta^{-k}$ over $\mathbb Q$ is $\Phi_{p^j}$, so $\Phi_{p^j}$ divides $P_D$ and $j\in J$.

\medskip
Consider the set formed from the powers of $p$ omitted in \eqref{eq:prime-power-complement}, namely
\[
 C=\bigoplus_{j\in J}p^{j-1}\{0,1,\ldots,p-1\}.
\]
Let $s=\#J$. We claim that $q=\#C=p^s$.
By successive division by $p$ we recover the digits in the sum defining each element of $C$.
Thus the $p^s$ choices of coefficients give distinct integers in $\{0,\ldots,M-1\}$ and
\[
 P_C(z)=\prod_{j\in J}\left(\sum_{\ell=0}^{p-1}z^{\ell p^{j-1}}\right)
       =\prod_{j\in J}\Phi_{p^j}(z).
\]
Each factor in the last product divides $P_D$ by the definition of $J$.
Since the factors are distinct and irreducible over $\mathbb Q$, their product $P_C$ divides $P_D$ in $\mathbb Q[z]$.
Moreover, $P_C$ is monic, so division in $\mathbb Z[z]$ gives $P_D=P_CQ$ with $Q\in\mathbb Z[z]$.
At $z=1$ we have $q=p^sQ(1)$.
Thus $Q(1)$ is a positive integer and $q\geq p^s$.

\medskip
For the reverse inequality, we use the normalization $w(0)=1$.
For $1\leq k<M$ with $\widehat w(k)\ne0$, the order of $\zeta^{-k}$ is $p^j$ for some $j\in J$ by the argument following~\eqref{eq:cyclic-weak-fourier}.
Since $\Phi_{p^j}$ divides $P_C$, we have $P_C(\zeta^{-k})=0$.
It follows that $\widehat{\chi_C*w}(k)=P_C(\zeta^{-k})\widehat w(k)$ vanishes for $k\ne0$ and has value $p^sM/q$ at zero.
By the inversion formula \eqref{eq:prelim-finite-fourier},
\begin{equation}\label{eq:auxiliary-cyclic-convolution}
 \chi_C*w=\frac{p^s}{q}\chi_{\mathbb Z_M}.
\end{equation}
At the origin, the sum on the left of \eqref{eq:auxiliary-cyclic-convolution} contains the term $w(0)$ since $0\in C$.
By nonnegativity,
\[
 \frac{p^s}{q}=\sum_{c\in C}w(-c)\geq w(0)=1.
\]
Thus $q\leq p^s$, proving the claim.

\medskip
We next verify that the set $B$ in \eqref{eq:prime-power-complement} completes $D$ to a tiling modulo $M$.
For each $1\leq j\leq A$, the power $p^{j-1}$ occurs in exactly one of the sums defining $C$ and $B$.
Hence $C\oplus B=\{0,\ldots,M-1\}$ and
\[
 P_D(z)P_B(z)=Q(z)P_C(z)P_B(z)=Q(z)(1+z+\cdots+z^{M-1}).
\]
Since $q=p^s$, we have $Q(1)=1$.
Consequently, $P_D(\zeta^{-k})P_B(\zeta^{-k})$ equals $M$ for $k=0$ and vanishes for $1\leq k<M$.
By Fourier inversion \eqref{eq:prelim-finite-fourier}, $\chi_{\overline D}*\chi_B=\chi_{\mathbb Z_M}$.
Thus $\overline D\oplus B=\mathbb Z_M$.
By the equivalence in Subsection~\ref{subsec:periodic-weights}, $D\oplus(B+M\mathbb Z)=\mathbb Z$.
\end{proof}

\medskip
\begin{proof}[Proof of Theorem~\ref{thm:tiling-intro}]
Let $(a_n)_{n\in\mathbb Z}$ be as in Lemma~\ref{lem:recurrence}.
To write \eqref{eq:recurrence} as a convolution, take $w(n)=a_{-n}/q$.
Then \eqref{eq:bounds} ensures that $0\leq w\leq1$ and $w(0)=1$.
With $-n$ in place of $n$, equation \eqref{eq:recurrence} becomes
\begin{equation}\label{eq:weak-tiling}
 (\chi_D*w)(n)=\sum_{d\in D}w(n-d)
 =\frac1q\sum_{d\in D}a_{d-n}=1\qquad(n\in\mathbb Z).
\end{equation}
Thus $w$ is a normalized weak tiling weight for $D$.
By the equivalence following Definition~\ref{def:weak-tiling-integers}, $D$ is a weak tile, which proves part~(i).

\medskip
If $z^{p^A}=1$ for every $z\in U_D$, then $p^A$ is a period of $(a_n)$ by Lemma~\ref{lem:bounded-recurrence} and hence also a period of $w$.
In view of \eqref{eq:weak-tiling} and the normalization $w(0)=1$, Lemma~\ref{lem:prime-power-tiling} gives $D\oplus(B+p^A\mathbb Z)=\mathbb Z$ with $B$ as in \eqref{eq:prime-power-complement}.
\end{proof}

\medskip
\begin{proof}[Proof of Corollary~\ref{cor:difference-obstruction}]
Suppose to the contrary that $D$ is a weak tile.
By the equivalence following Definition~\ref{def:weak-tiling-integers}, we can choose a normalized weak tiling weight $w$ for $D$.
For each $d\in D$, we have $h-d\in D-D$ by hypothesis and $h-d\ne0$ since $h\notin D$.
By~\eqref{eq:difference-vanishing}, every term in $(\chi_D*w)(h)=\sum_{d\in D}w(h-d)$ vanishes.
But $(\chi_D*w)(h)=1$, a contradiction.
Theorem~\ref{thm:tiling-intro}(i) now rules out spectrality.
\end{proof}

\medskip
Corollary~\ref{cor:difference-obstruction} rules out a weak tiling of $\mathbb Z\setminus D$ by $D$ whenever we can add a point to $D$ without creating any new differences.
Indeed, for $F=D\cup\{h\}$ we have $F-F=D-D$ if and only if $h-D\subset D-D$, by symmetry of $D-D$.
The corollary is thus a discrete analogue of the packing obstruction in~\cite{KolountzakisLevMatolcsi2023}.
For example, let $D$ be a proper subset of $\{0,\ldots,L\}$ with $D-D=\{-L,\ldots,L\}$.
Then we may take for $h$ any missing digit in $\{0,\ldots,L\}$.

\begin{remark}
Even for an integer tile, a normalized weak tiling weight may take nonintegral values and fail to be positive definite.
Take $D=\{0,1,4,5\}$ and consider the two sets $T_1=\{0,2\}+8\mathbb Z$ and $T_2=\{0,6\}+8\mathbb Z$.
Modulo $8$, each of the translates $D+2$ and $D+6$ fills the four residue classes $2,3,6,7$ missing from $D$.
Hence $D\oplus T_1=D\oplus T_2=\mathbb Z$.
The convex combination $w=\frac13\chi_{T_1}+\frac23\chi_{T_2}$ therefore satisfies $w(0)=1$ and $\chi_D*w=\chi_{\mathbb Z}$.
But $w(2)=1/3$ and $w(-2)=2/3$.
A real positive definite function on $\mathbb Z_8$ must be even, so $w$ is not positive definite.
\end{remark}

\begin{remark}\label{rem:order-sixteen}
The hypothesis on the orders of the roots in Theorem~\ref{thm:tiling-intro}(ii) does not by itself ensure that $D$ tiles $\mathbb Z$.
For instance, let $D=\{0,1,3,8,9,11\}$.
Then $P_D(z)=(1+z^8)(1+z+z^3)$.
To see that the second factor has no root on the unit circle, suppose that $|z|=1$ and $1+z+z^3=0$.
Taking complex conjugates, we have $1+z^{-1}+z^{-3}=0$, whence
\[
 0=(1+z+z^3)-z^3(1+z^{-1}+z^{-3})=z(1-z).
\]
Since $|z|=1$, we must have $z=1$, yet $1+z+z^3=3$ at $z=1$.
It follows that every $z\in U_D$ satisfies $z^8=-1$ and has order $16$.
On the other hand, $2\notin D$ and
\[
 2-D=\{2,1,-1,-6,-7,-9\}
 =\{3-1,1-0,0-1,3-9,1-8,0-9\}\subset D-D.
\]
By Corollary~\ref{cor:difference-obstruction}, $D$ is not a weak tile.
In particular, $D$ cannot tile $\mathbb Z$.
Indeed, if $D\oplus T=\mathbb Z$, choose any $t\in T$.
Then $D\oplus(T-t)=\mathbb Z$ and $0\in T-t$, so $\chi_{T-t}$ is a normalized weak tiling weight.
The equivalence following Definition~\ref{def:weak-tiling-integers} would then give a weak tiling of $\mathbb Z\setminus D$ by $D$, a contradiction.
\end{remark}

\medskip
If $\mu_{b,D}$ is spectral, Theorem~\ref{thm:tiling-intro}(i) provides a normalized weak tiling weight for $D$.
To prove that $D$ tiles $\mathbb Z$, it suffices to construct such a weight taking only the values $0$ and $1$.
Recall that the numbers $a_n$ in Lemma~\ref{lem:recurrence} come from the operators $U^nM_0U^{-n}$.
After division by $q$, the operators are orthogonal projections.
If the projections commute, we can use their eigenvalues to construct the desired weight.

\begin{proposition}\label{prop:commuting-tiling}
Let $\mu_{b,D}$ be spectral and let $U$ and $M_0$ be as in the proof of Lemma~\ref{lem:recurrence}.
Take $P_n=q^{-1}U^nM_0U^{-n}$ for $n\in\mathbb Z$.
If $P_nP_m=P_mP_n$ for all $n,m\in\mathbb Z$, then $D$ tiles $\mathbb Z$.
\end{proposition}
\begin{proof}
We first identify the range of $P_0$.
Write $\mu=\mu_{b,D}$, $K=\supp\mu$, $K_d=S_d(K)$ and $\nu_d=(S_d)_*\mu$.
For $d\in D\setminus\{0\}$ we have $\nu_d\leq q\mu$ and $\nu_d$ is supported on $K_d$.
Hence by Theorem~\ref{thm:prelim-no-overlap},
\[
 \nu_d(K_0)=\nu_d(K_0\cap K_d)\leq q\mu(K_0\cap K_d)=0.
\]
Thus only $\nu_0$ contributes to the restriction of $q\mu=\sum_{d\in D}\nu_d$ to $K_0$.
For any Borel set $E$ we have
\[
 q\mu(E\cap K_0)=\nu_0(E\cap K_0)=\nu_0(E).
\]
In particular, $\mu(K_0)=1/q$ and $d\nu_0/d\mu=q\chi_{K_0}$ almost everywhere.
Hence $P_0g=\chi_{K_0}g$, so $P_0$ is the orthogonal projection onto the nonzero subspace of functions supported on $K_0$.
Each $P_n=U^nP_0U^{-n}$ is therefore a nonzero orthogonal projection as well.
Conjugating the sum in \eqref{eq:conjugacy} by $U^n$ and dividing by $q$, we get
\begin{equation}\label{eq:projection-tiling}
 \sum_{d\in D}P_{n+d}=I\qquad(n\in\mathbb Z).
\end{equation}

\medskip
For a fixed $n$ the sum in \eqref{eq:projection-tiling} involves only the $q$ projections with indices in $n+D$.
We may thus allow the common eigenvector to depend on $n$, provided we choose the eigenvalues consistently.
More precisely, we shall choose $\varepsilon_j\in\{0,1\}$ for all $j\in\mathbb Z$ so that every finite collection of the equations $P_jg=\varepsilon_jg$ has a common nonzero solution.
Enumerate the integers without repetition as $j_0=0,j_1,j_2,\ldots$.
Set $\varepsilon_0=1$ and take $V_0$ to be the range of $P_0$.
Suppose we have chosen $\varepsilon_{j_0},\ldots,\varepsilon_{j_{r-1}}$ so that
\[
 V_{r-1}=\{g\in L^2(\mu)\mid P_{j_k}g=\varepsilon_{j_k}g
                         \text{ for }0\leq k<r\}\ne\{0\}.
\]
Fix a nonzero $g\in V_{r-1}$.
If $P_{j_r}g=0$, we can take $\varepsilon_{j_r}=0$ and retain $g$ as a common eigenvector.
Otherwise, since the projections commute, we have $P_{j_k}P_{j_r}g=P_{j_r}P_{j_k}g=\varepsilon_{j_k}P_{j_r}g$ for $k<r$.
Thus $P_{j_r}g$ is a nonzero vector in $V_{r-1}$.
Since $P_{j_r}^2g=P_{j_r}g$, we can take $\varepsilon_{j_r}=1$ with common eigenvector $P_{j_r}g$.
In either case $V_r=\{f\in V_{r-1}\mid P_{j_r}f=\varepsilon_{j_r}f\}\ne\{0\}$, completing the induction.

\medskip
Now fix $n\in\mathbb Z$ and choose $r$ large enough that $n+D\subset\{j_0,\ldots,j_r\}$.
For any nonzero $g\in V_r$, equation \eqref{eq:projection-tiling} takes the form
\[
 g=\sum_{d\in D}P_{n+d}g=\left(\sum_{d\in D}\varepsilon_{n+d}\right)g.
\]
Since $g\ne0$, we have $\sum_{d\in D}\varepsilon_{n+d}=1$ for every $n\in\mathbb Z$.
Let $T=\{t\in\mathbb Z\mid\varepsilon_{-t}=1\}$.
With $-n$ in place of $n$, the last sum becomes
\[
 (\chi_D*\chi_T)(n)=\sum_{d\in D}\varepsilon_{d-n}=1,
\]
so $D\oplus T=\mathbb Z$.
\end{proof}

\medskip
For certain pairs of indices the commutativity in Proposition~\ref{prop:commuting-tiling} is automatic.
Any two projections with distinct indices in the same sum in~\eqref{eq:projection-tiling} have orthogonal ranges.
Indeed, take $e\in D$ and let $g$ belong to the range of $P_{n+e}$.
Expanding $\langle Ig,g\rangle$ by \eqref{eq:projection-tiling}, we find
\[
 \|g\|^2=\sum_{d\in D}\langle P_{n+d}g,g\rangle
         =\sum_{d\in D}\|P_{n+d}g\|^2.
\]
The term $d=e$ already equals $\|g\|^2$.
Hence $P_{n+d}g=0$ for $d\ne e$ and so $P_{n+d}P_{n+e}=0$.
The argument covers all pairs $P_j,P_k$ with $j-k\in(D-D)\setminus\{0\}$.
If $j-k\notin D-D$, no sum in \eqref{eq:projection-tiling} contains both $P_j$ and $P_k$.
For such pairs the calculation does not establish commutativity.

\subsection{\texorpdfstring{Periodic normalized weak tiling weights}{Periodic normalized weak tiling weights}}\label{subsec:periodic-consequences}
In counting the roots of $P_D$ on the unit circle, we can in fact restrict attention to roots of unity.
If $D$ is a weak tile, we can choose a periodic normalized weak tiling weight by Theorem~\ref{thm:prelim-periodic-weak-tiling}.
Only roots of unity occur in the Fourier expansion of a periodic sequence.
Let $C_D$ denote the set of distinct roots of unity in $U_D$.
\begin{corollary}\label{cor:cyclotomic-weak-tiling}
If $D$ is a weak tile, then the following assertions hold.
\begin{enumerate}
\item[(i)] The number of roots satisfies $\#C_D\geq q-1$.
In the case of equality, $C_D=\{e^{2\pi i j/q}\mid1\leq j\leq q-1\}$ and $D$ is a complete residue system modulo $q$.
\item[(ii)] Suppose that for some prime $p$ and some integer $A\geq1$ we have $z^{p^A}=1$ for every $z\in C_D$.
Then $D$ tiles $\mathbb Z$.
\end{enumerate}
In particular, both conclusions hold whenever $\mu_{b,D}$ is spectral for some $b>1$.
\end{corollary}
\begin{proof}
By the equivalence following Definition~\ref{def:weak-tiling-integers}, $D$ admits a normalized weak tiling weight.
Let $L$ be as in Theorem~\ref{thm:prelim-periodic-weak-tiling} and choose a normalized weak tiling weight $y$ of period $L$.
As in the proof of Lemma~\ref{lem:weak-tiling}, the sequence $a_n=qy(-n)$ satisfies~\eqref{eq:recurrence-intro}.

\medskip
Write $U_D=\{z_1,\ldots,z_r\}$ and use the expansion~\eqref{eq:an} of Lemma~\ref{lem:bounded-recurrence}.
Since $a_{n+L}=a_n$, we have
\[
 1+\sum_{j=1}^r c_jz_j^Lz_j^n
 =1+\sum_{j=1}^r c_jz_j^n\qquad(n\in\mathbb Z).
\]
Comparing the coefficients by~\eqref{eq:coefficient-averages} gives $c_jz_j^L=c_j$ for every $j$.
Hence $z_j\in C_D$ whenever $c_j\ne0$.
For $J=\{j:c_j\ne0\}$ we therefore have $\#J\leq\#C_D$.
The lower bound $q-1\leq\#J$ follows from the proof of Theorem~\ref{thm:main1} since the coefficient estimate requires only~\eqref{eq:recurrence-intro}.

\medskip
If $\#C_D=q-1$, then $\#J=q-1$ and $\{z_j:j\in J\}=C_D$.
Since $\sum_{j\in J}c_j=q-1$ and $|c_j|\leq1$, equality forces $c_j=1$ for every $j\in J$.
Hence~\eqref{eq:power-sum} holds with $S=\{1\}\cup C_D$.
Since $(a_n)$ satisfies~\eqref{eq:recurrence-intro}, we have $a_{d-e}=0$ for distinct $d,e\in D$.
By~\eqref{eq:power-sum}, the rows of $H=q^{-1/2}(z^d)_{d\in D,z\in S}$ are therefore orthonormal.
Since $\#S=q$, the matrix $H$ is unitary.
As in the proof of Theorem~\ref{thm:main1}, column orthogonality implies $P_D(z/w)=0$ for distinct $z,w\in S$.
Since $z^L=w^L=1$, we also have $(z/w)^L=1$.
Thus $z/w\in C_D$ for $z\ne w$ and $S$ is closed under division.
Comparing products as in the proof of Theorem~\ref{thm:main1}, we conclude that $S$ consists of all $q$th roots of unity.
The orthogonality of the rows of $H$ then forces the $q$ digits to be distinct modulo $q$.

\medskip
Under the assumption of part~(ii), every order entering the definition of $L$ divides $p^A$.
Hence $L\mid p^A$, so $p^A$ is also a period of $y$.
It follows from Lemma~\ref{lem:prime-power-tiling} that $D$ tiles $\mathbb Z$.
If $\mu_{b,D}$ is spectral, then $D$ is a weak tile by Theorem~\ref{thm:tiling-intro}(i).
\end{proof}

\medskip
Recall that for $D=\{0,1,3,8,9,11\}$ every root in $U_D$ has order $16$, yet $D$ does not tile $\mathbb Z$.
Thus Corollary~\ref{cor:cyclotomic-weak-tiling}(ii) can fail if $D$ is not a weak tile.

\subsection{Weak tiling without integer tiling}\label{subsec:weak-not-tile}
By Lemma~\ref{lem:prime-power-tiling}, $D$ tiles $\mathbb Z$ if $D$ admits a normalized weak tiling weight whose period is a power of a prime.
The example of $60$ integers in~\cite{Bogani2026} shows that periodicity alone does not suffice.
Even if a periodic normalized weak tiling weight for $D$ is positive definite, $D$ need not tile $\mathbb Z$.
Fan and Kiss~\cite{FanKiss2026} constructed a set which pd-tiles $\mathbb Z_{324000}$ but does not tile the group.
The obstruction on the cyclic group rules out a tiling of $\mathbb Z$ of period $324000$ by the chosen representatives. A tiling with another period could still exist.
The necessary condition \eqref{eq:cm-necessary} allows us to exclude all periods at once.

\medskip
Take $n=16\cdot81\cdot125=162000$ and $N=2n$.
The Chinese remainder theorem identifies $\mathbb Z_n$ with $\mathbb Z_{16}\times\mathbb Z_{81}\times\mathbb Z_{125}$.
In the product group, consider the two sets
\begin{align*}
 F_0&=\{0,\ldots,7\}\times\{0,\ldots,26\}\times\{0,5,\ldots,120\},\\
 F_1&=\{0,2,\ldots,14\}\times
       \{u+9v\mid u=0,1,2,\ v=0,\ldots,8\}\times\{0,\ldots,24\}.
\end{align*}
Taking the representatives of $F_0$ and $F_1$ in $\{0,\ldots,n-1\}$, we define the even and odd digits of $D$ by
\begin{equation}\label{eq:fk-digits}
 D=\{2x\mid x\in F_0\}\cup\{2x+1\mid x\in F_1\}.
\end{equation}
Note that $0\in D$ since $0\in F_0$.
Each of the sets $F_0$ and $F_1$ contains $8\cdot27\cdot25=5400$ elements.
Since the union in \eqref{eq:fk-digits} is disjoint, $\#D=10800=2^4\cdot675$.

\begin{proposition}\label{prop:weak-not-tile}
The set $D$ defined by \eqref{eq:fk-digits} is a weak tile but not an integer tile.
Moreover, $D$ admits a normalized weak tiling weight of period $N=324000$ which is positive definite on $\mathbb Z_N$.
\end{proposition}
\begin{proof}
The sets $F_0$ and $F_1$ admit a common normalized weak tiling weight on $\mathbb Z_n$.
For each divisor $c$ of $n$, let $\sigma_c$ be the uniform probability measure on $\{x\in\mathbb Z_n\mid\gcd(x,n)=c\}$.
Fan and Kiss~\cite{FanKiss2026} denote by $\mu_d$ the uniform probability measure on the elements of additive order $d>1$.
Since $x\in\mathbb Z_n$ has order $n/\gcd(x,n)$, we have $\sigma_c=\mu_{n/c}$ for $c<n$.
In our notation the common weight
\[
 h=\chi_{\{0\}}+15\sigma_1+5\sigma_6+4\sigma_{12}
        +\sigma_{120}+2\sigma_{1800}+2\sigma_{10800}
\]
satisfies $\chi_{F_0}*h=\chi_{F_1}*h=\chi_{\mathbb Z_n}$ and $\widehat h\geq0$.
Each divisor $c$ appearing in the sum is strictly less than $n$, so $\sigma_c(0)=0$ and $h(0)=1$.
To combine the two convolution identities, take $w(2y)=h(y\bmod n)$ and $w(2y+1)=0$ for $y\in\mathbb Z$.
Thus $w$ is nonnegative with $w(0)=1$ and period $N$.
Only digits of parity $r$ contribute to the convolution at $2y+r$, so
\[
 (\chi_D*w)(2y+r)=\sum_{x\in F_r}h((y-x)\bmod n)=1
 \qquad(r=0,1).
\]
Thus $w$ is a normalized weak tiling weight for $D$.
By the equivalence following Definition~\ref{def:weak-tiling-integers}, $D$ is a weak tile.
Only the even terms enter the Fourier transform of $w$ on $\mathbb Z_N$.
Since $N=2n$, we have
\[
 \widehat w(k)=\sum_{y=0}^{n-1}h(y)e^{-2\pi i(2y)k/N}
             =\widehat h(k\bmod n)\geq0.
\]
Thus $w$ is positive definite on $\mathbb Z_N$.

\par
\medskip
It remains to rule out a tiling of $\mathbb Z$ by $D$.
Suppose such a tiling exists.
According to Lemma~\ref{lem:prelim-cyclotomic-values}, the only even factors in the product \eqref{eq:cm-necessary} are the factors $\Phi_{2^j}(1)=2$.
Since $\#D=2^4\cdot675$ with $675$ odd, exactly four distinct indices $j\geq1$ must satisfy $\Phi_{2^j}\mid P_D$.
We can rule out $j=2$ by evaluating $P_D$ at $i$.
The first coordinate in $F_0$ takes even and odd values equally often, whereas in $F_1$ the first coordinate is always even.
Hence
\[
 P_D(i)=\sum_{x\in F_0}(-1)^x+i\sum_{x\in F_1}(-1)^x=5400i\ne0.
\]
Since $\Phi_4(i)=0$, we conclude that $\Phi_4$ does not divide $P_D$.

\medskip
To rule out every $j\geq5$, we count the digits in the residue class $0$ modulo $16$.
By \eqref{eq:fk-digits}, the multiples of $16$ in $D$ are precisely the digits $2x$ with $x\in F_0$ and $8\mid x$.
Of the allowed first coordinates $0,\ldots,7$, only $0$ is divisible by $8$.
The other coordinates can take $27$ and $25$ values, respectively, so $\#(D\cap16\mathbb Z)=27\cdot25=675$ is odd.
Suppose now that $P_D(z)=\Phi_{2^j}(z)Q(z)$ for some $j\geq5$ and $Q\in\mathbb Z[z]$.
As $16\mid 2^{j-1}$, we have
\[
 P_D(z)=(1+z^{2^{j-1}})Q(z)\equiv 2Q(z)\pmod{z^{16}-1}.
\]
Hence every coefficient of the remainder of $P_D$ upon division by $z^{16}-1$ is even.
But reducing the exponents in $P_D$ modulo $16$ leaves one contribution to the constant term for each digit in $D\cap16\mathbb Z$.
The constant term is therefore $675$, a contradiction.
Only the three indices $j=1,3,4$ remain, whereas \eqref{eq:cm-necessary} requires four.
\end{proof}

\medskip
The conclusion of Theorem~\ref{thm:tiling-intro}(i) alone does not imply integer tiling, even if the normalized weak tiling weight is periodic and positive definite.
Proposition~\ref{prop:weak-not-tile} leaves open the question of whether spectrality of $\mu_{b,D}$ forces $D$ to tile $\mathbb Z$.
\par

\section{Digit sets of prime cardinality}\label{sec:prime-cardinality}
We turn to the proof of Theorem~\ref{cyclotomic-prime-bases}.
Throughout the section, $\#D=p$ is prime.
The orders of the roots of $P_D$ will enter the proof in two ways.
For an integer $b$, let $\lambda$ and $\lambda'$ be distinct elements of an orthogonal set for $\mu_{b,D}$.
By \eqref{eq:prelim-orthogonality} and \eqref{eq:cyclotomic-fourier-zeros}, we have $\lambda-\lambda'=b^kt$ for some $k\geq1$ and $t\in\mathcal Z(m_D)$.
If $z=e^{2\pi it}$ is a root of unity, then $b^kt\in\mathbb Z$ precisely when $\operatorname{ord}(z)$ divides $b^k$.
We use the divisibility condition to rule out infinite orthogonal sets for certain values of $b$.
To construct a spectrum, suppose that all roots of $P_D$ lie on the unit circle.
We shall find a root of order $p^a$ and use the corresponding cyclotomic factor to determine the residues of the digits after division by $\gcd D$.
For $p\mid b$, the residues will in turn determine a Hadamard triple.

\medskip
By~\cite{Dutkay-Jorgensen_2007}, we can deduce the next lemma from the orbits of the zeros of $m_D$ under multiplication by $b$ modulo $\mathbb Z$.
For completeness we give a direct proof.
\begin{lemma}\label{lem:root-order-obstruction}
Let $b$ be an integer and suppose that every $z\in U_D$ is a root of unity.
If $\operatorname{ord}(z)\nmid b^k$ for all $z\in U_D$ and $k\geq1$, then every orthogonal set for $\mu_{b,D}$ is finite.
In particular, $\mu_{b,D}$ is not spectral.
\end{lemma}
\begin{proof}
Write $\mu=\mu_{b,D}$.
Since every $z\in U_D$ is a root of unity, the lattice criterion in Subsection~\ref{subsec:fourier-orthogonality} provides a positive integer $M$ with $\mathcal Z(m_D)\subseteq M^{-1}\mathbb Z$.
For $t\in\mathcal Z(m_D)$ and $k\geq1$, we have $Mb^kt\in\mathbb Z$ since $b$ is an integer.
On the other hand, $z=e^{2\pi it}\in U_D$ and $\operatorname{ord}(z)\nmid b^k$.
Thus $e^{2\pi i b^kt}=z^{b^k}\ne1$ and $b^kt\notin\mathbb Z$.
It follows from \eqref{eq:cyclotomic-fourier-zeros} that
\begin{equation}\label{eq:root-order-lattice}
 \mathcal Z(\widehat\mu)
 =\bigcup_{k\geq1}b^k\mathcal Z(m_D)
 \subset\frac{1}{M}\mathbb Z,\qquad
 \mathcal Z(\widehat\mu)\cap\mathbb Z=\varnothing.
\end{equation}

\medskip
Let $\Lambda$ be a nonempty orthogonal set for $\mu$.
Fix $\lambda_0\in\Lambda$ and take $\Lambda'=\Lambda-\lambda_0$.
The equality $\Lambda'-\Lambda'=\Lambda-\Lambda$ and \eqref{eq:prelim-orthogonality} imply that $\Lambda'$ is also an orthogonal set for $\mu$.
Since $0\in\Lambda'$, every nonzero element of $\Lambda'$ is a zero of $\widehat\mu$.
By \eqref{eq:root-order-lattice}, $\Lambda'$ lies in $\frac{1}{M}\mathbb Z$ and no two distinct elements of $\Lambda'$ differ by an integer.
The lattice $\frac{1}{M}\mathbb Z$ has just $M$ residue classes modulo $\mathbb Z$.
Consequently $\#\Lambda=\#\Lambda'\leq M$.

\medskip
It remains to see that $L^2(\mu)$ is infinite dimensional.
Let $x_0$ be the largest point of $K=\supp\mu$.
Taking maxima in $K=\bigcup_{d\in D}S_d(K)$, we find $x_0=(x_0+\max D)/b$.
Thus $x_0=\max D/(b-1)>0$.
Since $0\in D$, the points $S_0^j(x_0)=b^{-j}x_0$, $j\geq1$, all belong to $K$ and are distinct.
Given $N\geq1$, choose disjoint open intervals $I_1,\ldots,I_N$ about the first $N$ points.
Each interval meets the support of $\mu$ and hence has positive $\mu$-measure.
The functions $\chi_{I_1},\ldots,\chi_{I_N}$ are therefore nonzero and mutually orthogonal in $L^2(\mu)$.
Since $N$ is arbitrary, no finite orthogonal set can be a spectrum of $\mu$.
\end{proof}

\medskip
Suppose now that $b=\ell^s$ for some prime $\ell$.
An order greater than $1$ can divide a power of $b$ only if the order is itself a power of $\ell$.
We shall see that the identity $P_D(1)=p$ rules out all such orders when $\ell\ne p$.
\begin{lemma}\label{lem:prime-power-obstruction}
Suppose that every $z\in U_D$ is a root of unity.
Let $\ell$ be a prime distinct from $p$ and let $s\in\mathbb N_+$.
Then every orthogonal set for $\mu_{\ell^s,D}$ is finite.
In particular, $\mu_{\ell^s,D}$ is not spectral.
\end{lemma}
\begin{proof}
As $P_D(1)=p$, no root of $P_D$ has order $1$.
Suppose that $P_D$ has a root of order $\ell^a$ with $a\geq1$.
Then $P_D=\Phi_{\ell^a}R$ for some $R\in\mathbb Z[z]$.
Evaluating at $1$ and using Lemma~\ref{lem:prelim-cyclotomic-values}, we find
\[
 p=P_D(1)=\Phi_{\ell^a}(1)R(1)=\ell R(1),
\]
contrary to $\ell\ne p$.
Thus $\operatorname{ord}(z)\nmid\ell^{sk}$ for every $z\in U_D$ and every $k\geq1$.
Lemma~\ref{lem:root-order-obstruction} with $b=\ell^s$ completes the proof.
\end{proof}

\medskip
For $p\mid b$, we shall construct a Hadamard triple after dividing the digits by $\gcd D$.
The next lemma identifies the residues we need modulo $p$.
\begin{lemma}\label{lem:cyclotomic-prime-digits}
If all the roots of $P_D$ lie on the unit circle, then all are roots of unity.
If in addition $\gcd D=1$, then $D$ is a complete residue system modulo $p$.
\end{lemma}
\begin{proof}
Let $\alpha_1,\ldots,\alpha_h$ be the roots of $P_D$, counted with multiplicity.
It suffices for the first assertion to prove that the powers of each $\alpha_j$ take only finitely many values.
Consider the polynomials
\[
 F_n(z)=\prod_{j=1}^h(z-\alpha_j^n),\qquad n\geq1.
\]
The coefficients of $F_n$ are symmetric polynomials in $\alpha_1,\ldots,\alpha_h$ with integer coefficients.
By the fundamental theorem of symmetric polynomials, we can express each coefficient as an integer polynomial in the elementary symmetric functions of the roots.
Up to sign, the elementary symmetric functions are the coefficients of the monic polynomial $P_D\in\mathbb Z[z]$.
Hence $F_n\in\mathbb Z[z]$.
Moreover, the coefficient of $z^{h-k}$ is a sum of $\binom{h}{k}$ terms of modulus one and so is bounded independently of $n$.
Only finitely many distinct polynomials $F_n$ can therefore occur.
Every power $\alpha_j^n$ is a root of $F_n$ and hence belongs to a fixed finite set.
We conclude that $\alpha_j^r=\alpha_j^s$ for some $r>s\geq1$.
Since $\alpha_j\ne0$, we have $\alpha_j^{r-s}=1$.

\medskip
We now use the primality of $P_D(1)=p$ to find a factor of $P_D$ of the form $\Phi_{p^a}$.
All roots of $P_D$ are roots of unity and none equals $1$.
Thus $P_D$ factors over $\mathbb Z$ into cyclotomic polynomials of orders $N\geq2$ and we have
\[
 P_D(z)=\prod_{N\geq2}\Phi_N(z)^{e_N},\qquad
 p=\prod_{N\geq2}\Phi_N(1)^{e_N},
\]
where only finitely many exponents $e_N$ are nonzero.
By Lemma~\ref{lem:prelim-cyclotomic-values}, $\Phi_N(1)=1$ unless $N=\ell^a$ for some prime $\ell$ and some $a\geq1$.
In the latter case $\Phi_{\ell^a}(1)=\ell$.
Since the product equals the prime $p$, a factor $\Phi_{p^a}$ must divide $P_D$ for some $a\geq1$.

\medskip
Assume now that $\gcd D=1$ and take $m=p^{a-1}$.
To see what the divisibility by $\Phi_{p^a}$ implies for the digits, we group the terms of $P_D$ according to the residues of the exponents modulo $p^a$.
Set
\[
 n_r=\#\{d\in D\mid d\equiv r\pmod{p^a}\}\quad(0\leq r<p^a),
 \qquad R(z)=\sum_{r=0}^{p^a-1}n_rz^r.
\]
The difference $P_D-R$ is divisible by $z^{p^a}-1$, so $\Phi_{p^a}$ divides $R$ as well.
Since $\deg R\leq pm-1$ and $\deg\Phi_{p^a}=(p-1)m$, the quotient $T=R/\Phi_{p^a}$ has degree at most $m-1$.
We can therefore write
\begin{equation}\label{eq:residue-factorization}
 R(z)=(1+z^m+\cdots+z^{(p-1)m})T(z),\qquad
 T(z)=\sum_{k=0}^{m-1}t_kz^k\in\mathbb Z[z].
\end{equation}
The powers of $z$ occurring in $z^{jm}T(z)$ have exponents between $jm$ and $(j+1)m-1$.
The intervals of exponents are disjoint for distinct $j$, so comparison of coefficients in \eqref{eq:residue-factorization} gives
\[
 n_{jm+k}=t_k\qquad(0\leq j<p,\ 0\leq k<m).
\]
In particular, $n_{jm}=t_0=n_0\geq1$ for each $0\leq j<p$ since $0\in D$.
Thus each of the $p$ classes $0,m,\ldots,(p-1)m$ modulo $pm$ contains a digit.
There are only $p$ digits, so $n_{jm}=1$ for $0\leq j<p$ and $n_r=0$ whenever $m\nmid r$.
Every digit is consequently divisible by $m$.
As $\gcd D=1$, we must have $m=1$ and the digits represent all residues modulo $p$ exactly once.
\end{proof}

\medskip
\begin{proof}[Proof of Theorem~\ref{cyclotomic-prime-bases}]
For part~(i), Lemma~\ref{lem:cyclotomic-prime-digits} implies that every root of $P_D$ is a root of unity.
By the lattice criterion in Subsection~\ref{subsec:fourier-orthogonality}, the zeros of $m_D$ lie in a lattice.
Theorem~\ref{thm:prelim-an-wang} now implies that $b$ is an integer whenever $\mu_{b,D}$ is spectral.

\medskip
Suppose next that $b=pm$ for some $m\in\mathbb N_+$.
We first divide out the common factor of the digits.
Take $c=\gcd D$ and $D'=\{d/c\mid d\in D\}$, so that $\#D'=p$, $\gcd D'=1$ and $P_D(z)=P_{D'}(z^c)$.
If $w$ is a root of $P_{D'}$, choose $z$ with $z^c=w$.
Since $P_D(z)=0$, we have $|z|=1$ and therefore $|w|=1$.
By Lemma~\ref{lem:cyclotomic-prime-digits}, $D'$ is a complete residue system modulo $p$.

\medskip
Take $L=m\{0,1,\ldots,p-1\}$.
For $d,e\in D'$, the rows of the matrix for $(b,D',L)$ indexed by $d$ and $e$ have inner product
\[
 \frac{1}{p}\sum_{j=0}^{p-1}e^{2\pi i\frac{(d-e)mj}{b}}
 =\frac{1}{p}\sum_{j=0}^{p-1}e^{2\pi i\frac{(d-e)j}{p}}
 =\begin{cases}1,&d=e,\\0,&d\ne e.\end{cases}
\]
Indeed, if $d\ne e$ then $p\nmid d-e$, so the ratio $e^{2\pi i(d-e)/p}$ in the geometric sum is a $p$th root of unity other than $1$.
The square matrix has orthonormal rows, so $(b,D',L)$ is a Hadamard triple.
Theorem~\ref{thm:prelim-hadamard} provides a spectrum $\Lambda'$ of $\mu_{b,D'}$.
To return to $D$, take $R=(b)$, $M=(c)$ and $B=D'$ in Lemma~\ref{lem:linear-change}.
Since $MRM^{-1}=R$ and $cD'=D$, the set $\frac{1}{c}\Lambda'$ is a spectrum of $\mu_{b,D}$.

\medskip
For part~(ii), let $b=\ell^s$.
If $\ell=p$ then $b\in p\mathbb N_+$, so $\mu_{\ell^s,D}$ is spectral by part~(i).
If $\ell\ne p$, recall from Lemma~\ref{lem:cyclotomic-prime-digits} that every $z\in U_D$ is a root of unity.
Lemma~\ref{lem:prime-power-obstruction} therefore rules out a spectrum for $\mu_{\ell^s,D}$.

\medskip
Finally, assume as in part~(iii) that the order of every root of $P_D$ is divisible by $p$.
If $\mu_{b,D}$ is spectral, then $b$ is an integer by part~(i).
Since all the roots in $U_D$ are roots of unity, Lemma~\ref{lem:root-order-obstruction} forces $\operatorname{ord}(z)\mid b^k$ for some $z\in U_D$ and some $k\geq1$.
Hence $p\mid b^k$ and thus $p\mid b$ since $p$ is prime.
The converse follows from part~(i).
\end{proof}

\section{Applications to digit sets}\label{sec:even-deletions}
Consider the set $D=\{0,1,3,5,6\}$ of Corollary~\ref{cor:five-digit-example}.
The omission of $2$ and $4$ from $\{0,1,\ldots,6\}$ leaves the difference set unchanged.
Indeed, $2=3-1$ and $4=5-1$, while every digit in $D$ is already a difference since $0\in D$.
More generally, the difference set of $\{0,1,\ldots,2m\}$ remains unchanged when we omit any of the even digits strictly between the endpoints.

\begin{theorem}\label{thm:even-deletions}
Let $m\geq2$ be an integer and take
\[
 D_{m,E}=\{0,1,\ldots,2m\}\setminus E,\qquad
 \varnothing\ne E\subseteq\{2,4,\ldots,2m-2\}.
\]
Then $D_{m,E}$ is not a weak tile.
In particular, $\mu_{b,D_{m,E}}$ is not spectral for any $b>1$.
\end{theorem}
\begin{proof}
Write $D=D_{m,E}$.
We claim that
\begin{equation}\label{eq:full-difference-interval}
 D-D=\{-2m,-2m+1,\ldots,2m\}.
\end{equation}
Indeed, every difference of two digits has absolute value at most $2m$.
Conversely, $0$ and $2m$ belong to $D-D$ since both endpoints belong to $D$.
For odd $k$ with $1\leq k<2m$ we have $k=k-0\in D-D$.
For even $k$ in the same range we have $k=(k+1)-1\in D-D$ since $k+1$ and $1$ are odd digits.
Reversing the order of subtraction accounts for all negative integers down to $-2m$, proving \eqref{eq:full-difference-interval}.

\medskip
Now choose any $h\in E$.
Then $h\notin D$ and $|h-d|\leq2m$ for every $d\in D$.
Hence $h-D\subseteq D-D$ by \eqref{eq:full-difference-interval}.
Both assertions follow from Corollary~\ref{cor:difference-obstruction}.
\end{proof}

\medskip
The symmetry of the set $\{0,1,3,5,6\}$ plays no role in the argument.
Since $0$ and $2m$ are the extreme points of $D_{m,E}$, the only possible center of symmetry is $m$.
Thus $D_{m,E}$ is centrally symmetric if and only if $E=2m-E$.
For instance, $m=4$ and $E=\{2,4\}$ give the nonsymmetric set $\{0,1,3,5,6,7,8\}$.

\medskip
When we omit exactly two even digits, we can also prove non-spectrality by counting the roots of $P_D$ on the unit circle.
\begin{corollary}\label{thm:two-even-deletions}
Let $m,r,s$ be integers with $m\geq3$ and $1\leq r<s\leq m-1$.
If $D_{m,r,s}=\{0,1,\ldots,2m\}\setminus\{2r,2s\}$, then $\mu_{b,D_{m,r,s}}$ is not spectral for any $b>1$.
\end{corollary}
\begin{proof}
The assertion follows from Theorem~\ref{thm:even-deletions} with $E=\{2r,2s\}$.
For the alternative proof, take $D=D_{m,r,s}$ and $q=2m-1$.
There are $m-1$ even digits and $m$ odd digits in $D$, so $P_D(-1)=-1$.
On the other hand, $P_D(0)=1$ and $P_D(x)\to+\infty$ as $x\to-\infty$ since the leading term is $x^{2m}$.
Thus $P_D$ has a root in each of $(-\infty,-1)$ and $(-1,0)$.
Neither root has modulus one, so $\#U_D\leq2m-2=q-1$.
Since $0$ and $2m-1$ represent the same residue modulo $q$, Corollary~\ref{cor:nonsp} excludes spectrality even when equality holds.
\end{proof}

\begin{proof}[Proof of Corollary~\ref{cor:five-digit-example}]
For $m=3$, $r=1$ and $s=2$, we have $D_{m,r,s}=\{0,1,3,5,6\}$.
Corollary~\ref{thm:two-even-deletions} therefore excludes spectrality for every $b>1$.
\end{proof}

\medskip
To see why Theorem~\ref{thm:prelim-an-wang} does not apply to $D=\{0,1,3,5,6\}$, we examine the roots of $P_D$ on the unit circle.
Akhmedov and Fulghesu~\cite{AkhmedovFulghesu2019} also studied the polynomial $P_D$.
\begin{lemma}\label{lem:roots}
Let $D=\{0,1,3,5,6\}$.
The polynomial $P_D$ has six simple roots.
Two are real and have the form $\rho,\rho^{-1}$ with $-1<\rho<0$.
The remaining four lie on the unit circle and none is a root of unity.
In particular, $\mathcal Z(m_D)\not\subseteq\alpha\mathbb Z$ for any $\alpha>0$.
\end{lemma}
\begin{proof}
The symmetry $D=6-D$ allows us to reduce the equation $P_D(z)=0$ to a cubic.
For $z\ne0$, write $y=z+z^{-1}$.
Then $z^{-3}P_D(z)=(z^3+z^{-3})+(z^2+z^{-2})+1$.
Since $z^3+z^{-3}=y^3-3y$ and $z^2+z^{-2}=y^2-2$, we have
\begin{equation}\label{eq:five-digit-cubic}
 P_D(z)=z^3 Q(z+z^{-1}),\qquad Q(y)=y^3+y^2-3y-1.
\end{equation}
At $-4,-2,-1,0,2$ the values of $Q$ are $-37,1,2,-1,5$, respectively.
The three changes of sign locate the three real roots $y_0\in(-4,-2)$, $y_1\in(-1,0)$ and $y_2\in(0,2)$.
By \eqref{eq:five-digit-cubic}, $P_D(z)=\prod_{k=0}^2(z^2-y_kz+1)$.
For $k=1,2$ the two roots of $z^2-y_kz+1=0$ are $e^{\pm i\theta_k}$, where $\theta_k=\arccos(y_k/2)$.
For $k=0$ the inequality $y_0<-2$ implies that both roots are real, negative and distinct.
As the product of the two roots is one, we may denote the roots by $\rho\in(-1,0)$ and $\rho^{-1}<-1$.
No two factors have a common root, since each $z\ne0$ determines a unique value of $z+z^{-1}$.
Figure~\ref{fig:mask-root-locations} illustrates the correspondence.
\par
\begin{figure}[!htbp]
\captionsetup{margin=0pt}
\centering
\includegraphics[width=0.98\linewidth,trim=1.2pt 1.2pt 1.2pt 1.2pt]{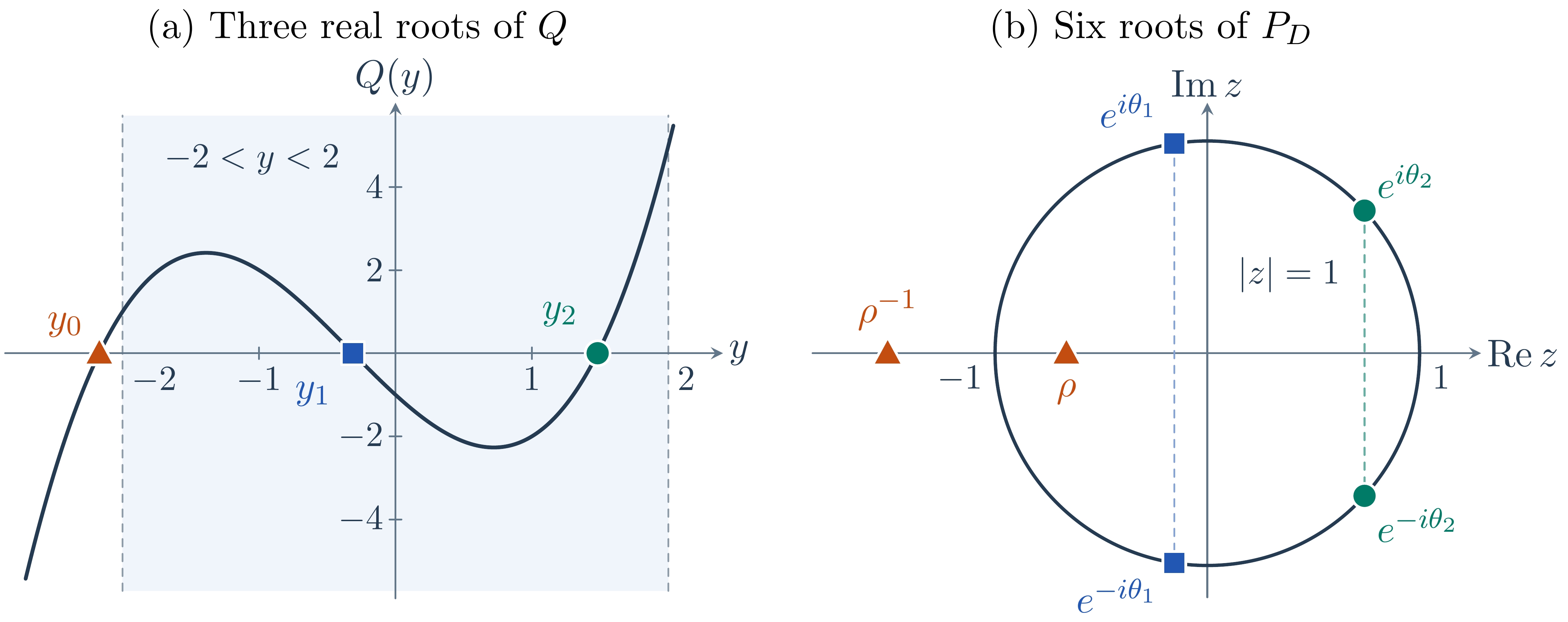}
\caption{Matching symbols pair $y_k$ with the two roots of $z^2-y_kz+1=0$.}
\label{fig:mask-root-locations}
\end{figure}

\medskip
It remains to rule out roots of unity.
For each $N\geq1$ we wish to express the condition $z^N=1$ by a polynomial equation in $y=z+z^{-1}$.
Define $F_0(x)=2$, $F_1(x)=x$ and $F_{n+1}(x)=xF_n(x)-F_{n-1}(x)$ for $n\geq1$.
Then $F_n\in\mathbb Z[x]$ and
\[
 F_n(z+z^{-1})=z^n+z^{-n}\qquad(z\ne0).
\]
Indeed, the identity holds for $n=0,1$ by definition.
For the induction step, multiply $z^n+z^{-n}$ by $z+z^{-1}$ and subtract $z^{n-1}+z^{-(n-1)}$.
The two terms left are $z^{n+1}$ and $z^{-(n+1)}$.

\medskip
Suppose that $P_D(\zeta)=0$ and $\zeta^N=1$ for some $N\geq1$.
At $y=\zeta+\zeta^{-1}$ we have $Q(y)=0$ by \eqref{eq:five-digit-cubic} and $F_N(y)=2$ by the preceding identity.
We claim that $F_N(y_0)=2$ as well.
Indeed, the only possible rational roots of the monic cubic $Q$ are $1$ and $-1$.
Since $Q(1)=-2$ and $Q(-1)=2$, the cubic is irreducible over $\mathbb Q$.
Take $G=F_N-2$.
If $Q$ did not divide $G$, irreducibility would imply $\gcd(Q,G)=1$.
By the Euclidean algorithm we could then find $A,B\in\mathbb Q[x]$ with $AQ+BG=1$.
Evaluating at the common root $y$ would give $0=1$.
Hence $Q$ divides $G$ and in particular $G(y_0)=0$, as claimed.

\medskip
Now $y_0=\rho+\rho^{-1}$, so $2=F_N(y_0)=\rho^N+\rho^{-N}$.
Multiplying by $\rho^N$ and collecting terms, we get $(\rho^N-1)^2=0$, contrary to $|\rho|<1$.
Thus none of the four roots of $P_D$ on the unit circle is a root of unity.
By the lattice criterion in Subsection~\ref{subsec:fourier-orthogonality}, no lattice $\alpha\mathbb Z$ with $\alpha>0$ contains $\mathcal Z(m_D)$.
\end{proof}

\FloatBarrier
\medskip
\begin{remark}\label{rem:six-digit-comparison}
\begingroup
Corollary~\ref{cor:nonsp} counts all distinct roots of $P_D$ on the unit circle.
Corollary~\ref{cor:cyclotomic-weak-tiling}(i) counts only the roots of unity.
In the last three columns of the table, ``yes'' means that the indicated corollary rules out spectrality for every $b>1$.
\par\nobreak\smallskip
\noindent\makebox[\linewidth][c]{%
\renewcommand{\arraystretch}{1.18}%
\begin{tabular}{@{}lcccccc@{}}
\hline
$D$ & $q-1$ & $\#U_D$ & $\#C_D$ & Cor.~\ref{cor:nonsp} & Cor.~\ref{cor:cyclotomic-weak-tiling}(i) & Cor.~\ref{cor:difference-obstruction}\\
\hline
$\{0,1,3,5,6\}$    & $4$ & $4$ & $0$ & yes & yes & yes\\
$\{0,1,3,5,7,8\}$  & $5$ & $6$ & $2$ & no  & yes & yes\\
$\{0,1,3,8,9,11\}$ & $5$ & $8$ & $8$ & no  & no  & yes\\
\hline
\end{tabular}}\par
\smallskip
\noindent
The difference condition in Corollary~\ref{cor:difference-obstruction} holds with $h=2$ in all three cases.
Indeed, $2\notin D$ in each case.
The inclusion $2-D\subseteq D-D$ follows from~\eqref{eq:full-difference-interval} for the first two sets and from Remark~\ref{rem:order-sixteen} for the third.

\medskip
For $D=\{0,1,3,5,6\}$, Lemma~\ref{lem:roots} gives $\#U_D=4$ and $\#C_D=0$.
Since $\#U_D=q-1$, we must also check the residues to use Corollary~\ref{cor:nonsp}.
The digits $0$ and $5$ represent the same residue modulo $5$.

\medskip
For $D=\{0,1,3,5,7,8\}$, take $y=z+z^{-1}$ for $z\ne0$.
As in~\eqref{eq:five-digit-cubic}, we pair opposite powers of $z$ to get
\[
 z^{-4}P_D(z)=(y+1)R(y),\qquad R(y)=y^3-4y+2.
\]
The values of $R$ at $-3,-2,0,1,2$ are $-13,2,2,-1,2$, respectively.
Thus $R$ has one root in each of $(-3,-2)$, $(0,1)$ and $(1,2)$.
For each of the two positive roots and for $y=-1$, the equation $z^2-yz+1=0$ has two distinct roots on the unit circle.
The root of $R$ below $-2$ corresponds to two real roots off the circle.
Hence $\#U_D=6>5$ and Corollary~\ref{cor:nonsp} is inconclusive.

\medskip
None of the possible rational roots $\pm1,\pm2$ is a zero of $R$, so $R$ is irreducible over $\mathbb Q$.
The argument in the proof of Lemma~\ref{lem:roots} now applies to $R$ in place of $Q$.
If $R(\zeta+\zeta^{-1})=0$ and $\zeta^N=1$, then $R$ divides $F_N-2$.
But $R$ has a root below $-2$ and $F_N-2$ has none.
Hence $C_D$ consists of the two roots of $z^2+z+1=0$ corresponding to $y=-1$.
Since $\#C_D=2<5$, Corollary~\ref{cor:cyclotomic-weak-tiling}(i) rules out spectrality.

\medskip
Finally, for $D=\{0,1,3,8,9,11\}$, Remark~\ref{rem:order-sixteen} identifies the roots on the unit circle as the eight solutions of $z^8=-1$.
All eight have order $16$, so $\#C_D=\#U_D=8>5$.
Neither count rules out spectrality, whereas the difference condition does.
\par\endgroup
\end{remark}
\FloatBarrier

\medskip
\noindent{\bf Author Contributions and Use of Artificial Intelligence.}
All authors contributed equally to the conception of the study, the mathematical analysis and the preparation of the manuscript.
We used ChatGPT (OpenAI) in the literature search and in revising the organization and language of the paper.
We also used the model in developing and checking two parts of the argument.
First, the construction in Lemma~\ref{lem:recurrence} grew out of the model's suggestion to consider the numbers
$a_n=\langle U^nM_0U^{-n}f,f\rangle$ for a fixed unit vector $f$.
In revising the proof of Lemma~\ref{lem:bounded-recurrence}, we also drew on the model's comments to explain how boundedness in both directions excludes roots off the unit circle and nonconstant polynomial factors in~\eqref{eq:an}.

\medskip
Second, the model provided an initial draft of Subsection~\ref{subsec:weak-not-tile} (``Weak tiling without integer tiling'').
The construction of the set and the weight on the finite cyclic group is due to Fan and Kiss.
Further exchanges with the model helped us develop and check the proof of Proposition~\ref{prop:weak-not-tile}.
In particular, we used the condition of Coven and Meyerowitz to exclude every possible tiling period.
Using code prepared with AI assistance, we verified by exact arithmetic that $(\chi_D*w)(n)=1$ for each residue $n$ modulo $324000$ and that $\widehat w\geq0$.
All authors have read and approved the manuscript and take full responsibility for its contents, including the mathematical statements, proofs and references.
\par

\medskip
\noindent{\bf Funding.} This work was supported by the NSFC (No. 12661016), the Jiangxi Provincial NSF (Nos. 20252BAC240186, 20242BAB26003), the Hunan Provincial NSF (No. 2024JJ3023) and the Doctoral Scientific Research Foundation of Gannan Normal University (No. BSJJ202241).

\medskip
\noindent{\bf Data Availability Statement.} No data were used for the research described in the article.

\medskip
\noindent{\bf Conflict of Interest.}
The authors declare no conflict of interest.

\renewcommand{\bibliofont}{\footnotesize}
\apptocmd{\thebibliography}{\setlength{\itemsep}{6.84pt plus 1pt minus .8pt}}{}{}

\end{document}